\documentclass[11pt]{amsart}
\usepackage[a4paper,margin=2.5cm]{geometry}
\usepackage[T1]{fontenc}
\usepackage{lmodern}
\usepackage{microtype}

\usepackage{amsmath,amsfonts,amssymb,mathtools,latexsym}
\usepackage{amsthm}
\usepackage[numbers,sort&compress]{natbib}

\usepackage{graphicx}
\usepackage{caption}
\usepackage{subcaption}
\usepackage{booktabs}
\usepackage{array}
\usepackage{float}
\usepackage{enumitem}
\usepackage{tikz}
\usetikzlibrary{positioning}
\usepackage{moreverb}
\usepackage{xcolor}

\usepackage[colorlinks=true,linkcolor=blue,citecolor=blue,urlcolor=blue]{hyperref}

\graphicspath{{images/}{figures/}}

\newcommand{\liam}[1]{}
\newcommand{\tommy}[1]{}

\let\paperOriginalSection\section
\let\paperOriginalSubsection\subsection
\let\paperOriginalSubsubsection\subsubsection
\newcommand{\chapter}{\paperOriginalSection}
\renewcommand{\section}{\paperOriginalSubsection}
\renewcommand{\subsection}{\paperOriginalSubsubsection}

\theoremstyle{plain}
\newtheorem{thm}{Theorem}[section]
\newtheorem{lem}[thm]{Lemma}
\newtheorem{cor}[thm]{Corollary}
\newtheorem{pro}[thm]{Proposition}

\theoremstyle{definition}
\newtheorem{defn}[thm]{Definition}
\newtheorem{exa}[thm]{Example}
\newtheorem{rem}[thm]{Remark}

\numberwithin{equation}{section}

\title[On the zeros of certain Drinfeld Eisenstein series for non-principal congruence subgroup]
      {On the zeros of certain Drinfeld Eisenstein series for non-principal congruence subgroup}

\author{Tommy Alan Ravelojoelitafika}
\email{tommy@aims.ac.za}


\begin{document}
\maketitle
\chapter*{Abstract} 
\addcontentsline{toc}{chapter}{Abstract}
Let $A=\mathbb{F}_q[T]$ and $K=\mathbb{F}_q(T)$, we introduce rank-$2$ partial Drinfeld Eisenstein series $E^{(k)}_{\left(\frac{u_1}{N},\frac{u_2}{N}\right)}(z)$ for $\Gamma(\mathfrak{n})$ and then construct $S^{(k)}_{\left(\frac{u_1}{N},\frac{u_2}{N}\right)}(z)=\sum_{s \in \mathbb{F}_q^*} E^{(k)}_{\left(s\frac{u_1}{N},\frac{u_2}{N}\right)}(z)$, for $k$ of the form $q^h-1$. These summed partial Eisenstein series will be shown to be modular forms for $$\Gamma'=\left\{\gamma\in \operatorname{GL}(2,A)\middle| \gamma\equiv \begin{pmatrix}a&0\\0&d\end{pmatrix} \pmod{\mathfrak{n}} \text{ and }a,d\in \mathbb{F}_q^*\right\}.$$ Our main result is the zero location of the $S^{(k)}_{\left(\frac{u_1}{N},\frac{u_2}{N}\right)}$ on the fundamental domain. More precisely,  for $q>2$, with $u_1,u_2\in A\setminus{0}$, $\deg(u_1),\deg(u_2)<\deg N=\delta$, and $d_i=\deg(u_i)$, their zeroes lies in the region $F_{d_2-d_1}$, when $d_2\geq d_1$, and $F_{\delta-d_1}$, with respective multiplicities $(q^h-1)(q-2)$ and $q^h-q$. In particular, the location of the first family of zeros is independent of the degree of the level. Finally, as an additional result, we consider the sum of translates of a partial Eisenstein series over the coset space
$\Gamma(\mathfrak n)\backslash\Gamma_0(\mathfrak n)$. We prove that the resulting series is a modular form for $\Gamma_0(\mathfrak n)$, obtain an explicit expression in terms of Goss polynomials when $\gcd(u_1,N)=1$, relate its zero locations and multiplicities to Gekeler's zero-location theorem and show that it vanishes identically when $\gcd(u_1,N)>1$. Our arguments to prove the main result rely on explicit expansions in terms of Goss polynomials and non-Archimedean analytic techniques.
\chapter{Introduction}
Drinfeld modular from serve as function field analogue of classical modular forms the same way Drinfeld module\cite{drinfeld1974elliptic} serve as function field analogue to elliptic curves. In Drinfeld setting, modular forms are studied through non-Archimedean analysis and the theory of rigid analytic geometry as well as the theory of rigid analytic functions. Let \(q\) be a prime power, \(A=\mathbb{F}_q[T]\), and
\(K=\mathbb{F}_q(T)\). We denote by \(K_\infty\) the completion
of \(K\) at the place at infinity and by \(C_\infty\) the
completed algebraic closure of \(K_\infty\). Throughout,
we normalize the absolute value by \(|T|=q\).
The Drinfeld upper half-plane is
\[
\Omega=C_\infty\setminus K_\infty.
\]
The group \(\mathrm{GL}_2(A)\) acts on \(\Omega\) by
Möbius transformations. For a matrix
\[
\gamma=
\begin{pmatrix}
a&b\\c&d
\end{pmatrix},
\]
we write
\[
\gamma z=\frac{az+b}{cz+d}.
\]

A fundamental part of the theory of Drinfeld modular forms is the study of
holomorphy at the cusps. This condition is expressed through expansions in
appropriate local parameters. In particular, for the
principal congruence subgroup
\[
\Gamma(N)=
\left\{
\gamma\in\mathrm{GL}_2(A):
\gamma\equiv I_2\pmod N
\right\},
\]
partial Eisenstein series provide a natural family of
modular forms whose expansions at infinity can be
described explicitly.
As a reminder rank-2 Drinfeld modular forms for $\Gamma(N)$ can be defined as follows \cite{GEKELER2012127} :
\newline
Let \(N\in A\setminus\{0\}\), and let
\[
\Gamma(N)
=
\left\{
\gamma\in\operatorname{GL}_2(A)
\mid
\gamma\equiv I_2\pmod N
\right\}.
\]

A function \(f:\Omega\longrightarrow C_\infty\) is called a
Drinfeld modular form of weight \(k\) for \(\Gamma(N)\) if:

\begin{enumerate}
    \item For every
    \[
    \gamma=
    \begin{pmatrix}
    a&b\\c&d
    \end{pmatrix}
    \in\Gamma(N),
    \]
    we have
    \[
    f(\gamma z)=(cz+d)^k f(z).
    \]

    \item For every \(\gamma\in\Gamma\), writing
    \[
    f|_k\gamma(z)
    =(cz+d)^{-k}f(\gamma z),
    \]
    the function \(f|_k\gamma\) admits a convergent expansion
    \[
    f|_k\gamma(z)
    =
    \sum_{i=0}^{\infty}a_i t_N(z)^i,
    \qquad a_i\in C_\infty,
    \]
    where
    \[
    t_N(z)=\frac{1}{e_{NA}(z)}
    \]
    is the uniformizer at infinity.
\end{enumerate}

These series have been studied extensively by Gekeler.
In particular, he established results concerning the
distribution of zeros of Eisenstein series for principal
congruence subgroups over rational function fields
\cite{GEKELER2012127}. His approach uses the expansion
of Eisenstein series in terms of Goss polynomials,
together with non-Archimedean estimates and Newton
polygons.

The purpose of this paper is to investigate finite sums
of rank-two partial Eisenstein series that transform
under a congruence subgroup larger than the principal
congruence subgroup. More precisely, let \(N\in A\)
be a monic nonconstant polynomial and let
\(u_1,u_2\in A\) satisfy
\[
0\leq\deg(u_1),\deg(u_2)<\deg N.
\]
For a positive integer \(k\), consider the partial
Eisenstein series
\[
E_{\frac{u_1}{N},\frac{u_2}{N}}^{(k)}(z)
=
\sum_{\substack{(a_1,a_2)\in K^2\\
(a_1,a_2)\equiv
(\frac{u_1}{N},\frac{u_2}{N})\pmod{A^2}}}
\frac{1}{(a_1z+a_2)^k}.
\]
These are modular forms for \(\Gamma(N)\).

For weights of the form
\[
k=q^h-1,\qquad h\geq1,
\]
we introduce the finite sum
\[
S_{\frac{u_1}{N},\frac{u_2}{N}}^{(k)}(z)
=
\sum_{s\in\mathbb{F}_q^\times}
E_{\frac{su_1}{N},\frac{u_2}{N}}^{(k)}(z).
\]
The choice of this particular orbit sum is motivated
by its transformation behaviour. Under the action of
the subgroup
\[
\Gamma'(N)=
\left\{
\gamma\in\mathrm{GL}_2(A):
\gamma\equiv
\begin{pmatrix}
a&0\\0&d
\end{pmatrix}
\pmod N,\quad
a,d\in\mathbb{F}_q^\times
\right\},
\]
the individual partial Eisenstein series are permuted
among themselves. Since \(q-1\) divides \(k\), the
resulting sum is invariant under the corresponding
slash action.

Our first result establishes this modularity.

\medskip

\noindent
\textbf{Theorem.}
For \(k=q^h-1\), the series
\[
S_{\frac{u_1}{N},\frac{u_2}{N}}^{(k)}(z)
\]
is a Drinfeld modular form of weight \(k\) and type
\(0\) for \(\Gamma'(N)\).

\medskip

The central problem is to determine how the summation
over \(\mathbb{F}_q^\times\) affects the distribution of
zeros. Unlike the individual partial Eisenstein series,
whose zero locations are governed by the degree
difference between the level and the first numerator,
the orbit sum exhibits an additional zero location
depending on the relative degrees of the two numerators.

To describe this precisely, put
\[
\delta=\deg N,\qquad
d_1=\deg u_1,\qquad d_2=\deg u_2.
\]
We use the fundamental domain
\[
\mathcal{F}=\{z\in\Omega:|z|=|z|_i\geq1\},
\qquad
|z|_i=\inf_{x\in K_\infty}|z-x|,
\]
and its slices
\[
\mathcal{F}_s=\{z\in F:|z|=|z|_i=q^s\}.
\]

Our main theorem gives the following zero distribution.

\medskip

\noindent
\textbf{Theorem.}
Suppose \(q>2\), \(k=q^h-1\), and
\(u_1,u_2\in A\setminus\{0\}\) satisfy
\[
\deg(u_1)=d_1<\delta,\qquad
\deg(u_2)=d_2<\delta.
\]
Then the zeros of
\[
S_{\frac{u_1}{N},\frac{u_2}{N}}^{(k)}(z)
\]
on \(F\), counted with multiplicity, lie on the
following slices:
\[
F_{d_2-d_1}
\quad\text{and}\quad
F_{\delta-d_1}.
\]
The first slice occurs only when \(d_2\geq d_1\).
The respective numbers of zeros are
\[
(q^h-1)(q-2)
\qquad\text{and}\qquad
q^h-q.
\]
There are no other zeros on \(F\).

\medskip

The appearance of the slice \(F_{d_2-d_1}\) is
particularly interesting: its location is determined
only by the relative degrees of \(u_1\) and \(u_2\),
and is therefore independent of the degree of the
level \(N\). This contrasts with the zero distribution
of the individual partial Eisenstein series studied
by Gekeler.

The proof of this result relies on an explicit
description of the orbit sum in terms of Goss
polynomials. The special form \(k=q^h-1\) allows us
to use the coefficients of the Carlitz logarithm
to obtain a rational expression for the relevant
functions. We then compare the spectral norms of
the different summands on the fundamental-domain
slices. This identifies a dominant contribution,
reducing the zero-counting problem to the analysis
of a single rational function.

The latter analysis uses Newton polygons to determine
the possible absolute values of its roots. Hensel's
lemma is then used to establish the existence and
rationality properties of roots with the required
absolute values. Finally, the multiplicities of the
zeros on the fundamental-domain slices are obtained
by counting their preimages under the Carlitz
exponential.

We also consider another construction arising from
the inclusion
\[
\Gamma(N)\subseteq\Gamma_0(N).
\]
Namely, we form the finite sum
\[
H_{\frac{u_1}{N},\frac{u_2}{N}}^{(k)}(z)
=
\sum_{\gamma\in\Gamma(N)\backslash\Gamma_0(N)}
\left(
E_{\frac{u_1}{N},\frac{u_2}{N}}^{(k)}
\big|_k\gamma
\right)(z).
\]
We prove that this series is a modular form for
\(\Gamma_0(N)\). When \(\gcd(u_1,N)=1\), we obtain
the explicit expression
\[
H_{\frac{u_1}{N},\frac{u_2}{N}}^{(k)}(z)
=
-N^k
\sum_{\substack{\bar a\in(A/(N))^\times\\a\in\bar a}}
G_{k,A}\bigl(t_A(az)\bigr).
\]
On the other hand, if \(\gcd(u_1,N)>1\), the
corresponding sum vanishes identically.

The paper is organized as follows. Section 2 recalls
the non-Archimedean analytic tools used throughout
the paper, including Newton polygons and Hensel's
lemma. Section 3 reviews lattice exponentials,
Drinfeld modules, and Goss polynomials. Section 4
develops the required \(t\)-expansions of rank-two
Eisenstein series and establishes the modularity,
zero-location, and trace results described above.

\textbf{\underline{Notation}:}
\begin{itemize}
  \item $\mathbb{F}_q$ : Finite field of size $q$.
  \item $A=\mathbb{F}_q[T]$ : ring of polynomials over $\mathbb{F}_q$ in the indeterminate $T$.
  \item $K=\mathbb{F}_q(T):$ Fraction field of $\mathbb{F}_q[T]$.
  \item $K_\infty$ completion of $K$ at infinity (wrt $|\cdot|=|\cdot|_\infty:=q^{-\nu_\infty}$, where $\nu_\infty=-\deg$)
  \item $C_\infty$: Completed algebraic closure of $K_\infty$
  \item $\Omega=C_\infty-K_\infty$
  \item ${[}i{]}=T^{q^i}-T$.
  \item $D_i = \displaystyle \prod_{j=1}^i[j]^{q^{i-j}}$ for $i>0$ and $D_0=1$
  \item $L_i = \displaystyle \prod_{j=1}^i[j]$ for $i>0$ and $L_0=1$
  \item $\tau:$ Frobenius morphism defined by $\tau(x)=x^q$
  \item $\Gamma{\mathfrak{(n)}}=\left\{\gamma \in \operatorname{GL}(2,A) \middle|\gamma \equiv\begin{pmatrix} 1 & 0 \\0 & 1      
  \end{pmatrix} \text{ mod } \mathfrak{n}\right\}$ for a fixed ideal $\mathfrak{n}$
  \item $\Gamma_0{\mathfrak{(n)}}=\left\{\gamma \in \operatorname{GL}(2,A) \,\middle|\, \gamma \equiv\begin{pmatrix} * & *\\ 0 & *      
  \end{pmatrix} \text{ mod } \mathfrak{n}\right\}$ for a fixed ideal $\mathfrak{n}$
  \item $y=o(x)$ means $|y|<|x|$ 
\end{itemize}

\section{Review on polynomial and formal series}
\begin{pro}\label{pro:F_q_linear}
    Let $f$ be an $\mathbb{F}_q$-linear formal power series. Then, $f=\sum_{i\geq 0}a_iX^{q^i}$ where $q=p^n$ and $p$ is prime.
\end{pro}
\begin{proof}
    We have $f(X+Y)=f(X)+f(Y)$. So, $f=\sum_{i\geq 0}a_i(X+Y)^{k_i}=\sum_{i\geq 0}a_i(X)^{k_i}+\sum_{i\geq 0}a_i(Y)^{k_i}$ such that $a_i\neq 0$. If $k_i=1$ we have $k_i=1=q^0$. If  $k_i\neq1$, since only $(X+Y)^{k_i}$ can contribute to the monomial in $X,Y$ of degree $k_i$ on the right-hand side, we have $(X+Y)^{k_i}=X^{k_i}+Y^{k_i}$. 
    Therefore $\binom{k_i}{j}\equiv 0\mod p$ for $j\notin\left\{ k_i,0\right\}$. Then, we have $\binom{k_i}{1}=k_i\equiv0\mod p$ hence $pr_1=k_i$. Thus, $(X^{pr_1}+Y^{pr_1})=(X+Y)^{pr_1}=(X^p+Y^p)^{r_1}$. By repeating the argument for $r_1$ and iterating, we eventually get $k_i=p^m$.
    Now since $f$ is $\mathbb{F}_q$ linear, we get $(\lambda X)^{p^m}=\lambda^{p^m}X^{p^m}$ for $\lambda \in \mathbb{F}_q$. So $\lambda$ is a root of $P=X^{p^m}-X$. Hence, by finite-field extension theory, $\mathbb{F}_q=\mathbb{F}_{p^{n}}\subset \mathbb{F}_{p^m}$; in particular $n|m$ this $k_i$ is of the form $p^{nt}=q^t$ which proves the Proposition.
\end{proof}
\begin{rem}
    The result from finite-field theory used in the proof of the above proposition is elementary. The argument of the proof uses the uniqueness of the root of a polynomial in the algebraic closure for the inclusion $\mathbb{F}_{p^{n}}\subset \mathbb{F}_{p^m}$ and the fact that a field extension is a vector space over its base field for $n\mid m$.
    For the details, we refer the reader to  \cite{Lidl_Niederreiter_1994}.
\end{rem}
\begin{pro}\label{pro:formal_inverse}
    Let $f(X)$ be a formal power series over some field $\mathbb{F}$. If $f(0)=0$ and $f'(0)\neq 0 $  then there exists a formal series $g(X)\in \mathbb{F}[[X]]$ such that $g(f(X))=f(g(X))=X$ (i.e., $g$ is the inverse of $f$).
\end{pro}
\begin{proof}
Since $f(0)=0\neq f'(0)$, we have 
$f(X)=\sum_{n\geq1} a_nX^n$ (we can assume without loss of generality that $a_1=1$)
Now let us construct the inverse $g(X)$ such that $f(g(X))=X$,
\newline Set $g(X)=\sum_{n\geq1} b_nX^n$,we  will construct the $b_i$ such that :
$$f(g(X))= g(X) + a_2g(X)^2+\dotsb +a_ng(X)^n+\dotsb =X$$  
In the above equation, we can see that the only terms which contribute to the coefficients of  $X$(on the right-hand side of the equation) are the terms from $g(X)$ since $X^2$ divides $(g(X))^n $ for all $ n\geq2$. Hence, we can determine $b_1$, now the terms which contribute to the coefficient of $X^n$ are at most the first $n-i$ coefficients of the $(g(X))^{i}$ which only depend on $b_1,\dotsc ,b_{n-i} $.  Thus, we get $P(b_1,\dotsc ,b_n)=0\cdot X^n=0$, where $P$ is a finite degree polynomial which is also a polynomial of degree $1$ in $b_n$ (since $b_n$ appears only in the coefficient we get from $g(X)$ and not in the coefficient we get from the $g(X)^{n-j}$ with $j\neq 0$, because only the $n-j$ terms from $(g(X))^j$ can contribute to the coefficient of a power of $X^n$). It follows that we can compute $b_n$ by knowing $b_1,\dotsc ,b_{n-1}$, in other words $b_n=Q(b_1,\dotsc ,b_{n-1})$ where $Q\in K[X_1,\dotsc ,X_{n-1}]$. Consequently, we can compute all the coefficients $b_i$ recursively, which construct a series $g$ with $f(g(X))=X$. 
We have $f'(g(X))g'(X)=(f(g(X)))'=1$ so $g'(0)\neq 0$. Furthermore, since $b_0=0$, from the above proof, there is a $g^{-1}(X)$ such that $g(g^{-1}(X))=X$ then $g(f(X))=g(f(g(g^{-1}(X))))=g(g^{-1}(X))=X$ hence $f(g(X))=g(f(X))=X$.  
\end{proof}
\begin{rem}\label{rem:Fq_sum_q^i}
     We can easily verify that $g$, the inverse of $f$ above, is $\mathbb{F}_q$-linear; hence, from Proposition \ref{pro:F_q_linear}, $g$ is also of the form $\sum_{i\geq 0}\beta_iX^{q^i}$.
\end{rem}
\begin{pro}\label{pro:group}
    Let $l\in \mathbb{N}$. We have the following equalities :
    \begin{enumerate}[label=(\roman*)]
    \item $ \displaystyle\sum_{s\in \mathbb{F}_q^*}s^{l}=\begin{cases}
       -1 & \text{if } (q-1) \mid l, \\
\phantom{-}0 & \text{if } (q-1) \nmid l.
    \end{cases}$
    \item For $s\in \mathbb{F}^*_q$, $ \displaystyle\prod_{\substack{c\in \mathbb{F}^*_q\\c\neq s}}\left( X-cY \right)=\sum_{i=0}^{q-2}(s)^{i}Y^iX^{q-2-i}$
    \end{enumerate}
\end{pro}
\begin{proof}
For (i), 
Suppose $q-1 \nmid l$. Then $l$ can be written as $(q-1)l'+l_0$ where $0<l_0<q-1$. Since $\mathbb{F}_q^*$ is a cyclic group, there is a generator $g\in \mathbb{F}_q^*$ such that for all $s\in \mathbb{F}_q^*$, there is an $i\in\mathbb{N}$ such that $s=g^i$ and we have $g^l=g^{(q-1)l'+l_0}=g^{l_0}\neq 1$. Hence, $\sum_{s\in \mathbb{F}_q^*}s^{l}=\sum_{i=0}^{q-2}(g^{l})^i=\frac{1-g^{l(q-1)}}{1-g^l}=\frac{1-1}{1-g^l}=0$.

Now suppose $q-1\mid l$. Then $s^l=1$ for all $s\in \mathbb{F}_q^*$ and $\sum_{i=0}^{q-2}1=1+\dotsb +1=-1$ (the sum of $q-1$ copies of $1$). 
For (ii), $\prod_{\substack{c\in \mathbb{F}^*_q\\c\neq s}}\left( X-cY \right)=\frac{\prod_{\substack{c\in \mathbb{F}_q}}\left( X-cY \right)}{X(X-sY)}$ ,but  we know that 
\[ \prod_{\substack{c\in \mathbb{F}_q}}\left( X-cY \right)=Y^q\prod_{\substack{c\in \mathbb{F}_q}}\left( \frac{X}{Y}-c \right) = Y^q\left( \frac{X^q}{Y^q}-\frac{X}{Y}\right)=X^q-XY^{q-1}=X(X^{q-1}-Y^{q-1}) \]
so
\[ \prod_{\substack{c\in \mathbb{F}_q}}\left( X-cY \right)=X(X^{q-1}-(sY)^{q-1}) = X(X-sY)\sum_{i=0}^{q-2}(s)^{i}Y^iX^{q-2-i} \]
hence
$$\prod_{\substack{c\in \mathbb{F}_q^*\\c\neq s}}\left( X-cY \right)=\frac{X(X-sY)\sum_{i=0}^{q-2}(s)^{i}Y^iX^{q-2-i}}{X(X-sY)}=\sum_{i=0}^{q-2}(s)^{i}Y^iX^{q-2-i}$$
\end{proof}

\chapter{Review on the structure of $\mathbb{C}_\infty$}

\begin{defn}
    Let $K$ be a field. An ultrametric norm $|\cdot|$ on $K$ is a norm that satisfies for all $(x,y)\in K^2 $, $|x+y|\leq \max(|x|,|y|)$, in that context, $K$ is called a non-Archimedean valued field.
\end{defn}
\begin{pro}
    Let $ K$ be a non-Archimedean valued field and $x,y\in K$. If $|x| \neq |y|$, then $|x+y|=\max(|x|,|y|)$.    
\end{pro}
\begin{proof}
    Since $|x|\neq|y|$, we can assume without loss of generality that $|x|<|y|$.
    We have $|x+y|\leq \max(|x|,|y|)=|y|$. We also have that $|y|=|y+x-x|\leq \max(|x+y|,|-x|)= \max(|x+y|,|x|)$. Furthermore, since $|x|<|y|$, we cannot have $|y|\leq|x|$, so $|y|\leq|x+y|$. Hence, the equality $|x+y|=|y|$. Thus, $|x+y|=\max(|x|,|y|)$.
\end{proof}
\begin{defn}(Newton's polygon)
Let $K$ be a field endowed with a non-Archimedean valuation $v$ and $f\in K[X]$ such that $f=\sum_{i=0}^{n}a_iX^i$. The Newton's polygon of $f$ is defined to be the lower boundary of the convex hull of the set of points $P_i=(i,\nu_K(a_i))$, omitting the indices $i$ with $a_i=0$.
    
\end{defn}
\begin{thm}\label{pro:polygon}
    With the above notation, let $\mu_1,\dotsc ,\mu_r$ be the slopes of the line segments of the Newton's polygon of $f$ arranged in increasing order and $\lambda_1,\dotsc ,\lambda_r$ be the corresponding length of line segments projected onto the $x$-axis. We then have :
    \begin{enumerate}[label=(\roman*)]

    \item the $\mu_i$ are distinct,

    \item $\sum_i \lambda_i=n$,

    \item if $\alpha$ is a root of $f$ then $\nu_K(\alpha)\in\left\{ -\mu_1, \dotsc ,-\mu_r \right\}$, 

    \item for every $i$, the number of roots whose valuation is equal to $-\mu_i$ is at most $\lambda_i$ with equality if $f$ splits into the product of linear factor over $K$.
    \end{enumerate}
\end{thm}
\begin{proof}
    \cite[Chapter 6, Section 3  ]{Cassels_1986}
\end{proof}
\begin{pro}(Hensel's lemma)\label{pro:hensel}
    Let $(K,\left|\cdot\right|)$ be a complete valued field, $\mathcal{O}_K$ its corresponding valuation ring with maximal ideal $\mathfrak{m}$, $k=\mathcal{O}_K/\mathfrak{m}$ and $f=a_0+a_1X+\dotsb +a_nX^n\in \mathcal{O}_K[X]$ such that $\max{|a_0|,\dotsc ,|a_n|}=1$. If $f$ admits modulo $\mathfrak{m}$ a factorisation $f(X)=\bar{g}(X)\bar{h}(X) \mod \mathfrak{m}$ into relatively prime polynomials $\bar g ,\bar h\in k[X]$ then $f$ admits a factorisation $f(X)=g(X)h(X)$ into polynomials $g,h\in \mathcal{O}_K[X]$ such that $\deg(g)=\deg(\bar g)$ and $g(X)\equiv \bar g(X) \mod \mathfrak{m}$ and $h(X)\equiv\bar h(X) \mod \mathfrak{m}$.
\end{pro}
\begin{proof}
    \cite[4.6]{neukirch1999ant}
\end{proof}

    \begin{pro}\label{pro:bounded_subconverge}
    Let $(u_n)_{n\in \mathbb{N}}$ be a bounded sequence in $K_\infty$. Then, $(u_n)_{n\mathbb{}}$ has a convergent subsequence.
\end{pro}
\begin{proof}
    Since $(u_n)_n\subset K_\infty$ is bounded, there is a $k_0$ such that $u_n=\sum_{k=k_0}^\infty \omega_{n,k}(\pi)^k$ where $\pi$ is the uniformizer of the place of $\mathcal{O}_\infty$, for example $\pi=\frac{1}{T}$, and $\omega_{n,k}\in \mathbb{F}_q$. Therefore, each $(\omega_{n,k})_n$ is a sequence in $\mathbb{F}_q$, which is finite. So, for any cluster point $v_0$ of $\omega_{n,k_0}$ there are infinitely many terms of the sequence of the form $u_{n_0}=\sum_{k=k_0}^\infty \omega_{n_0,k}(\pi)^k$ such that $\omega_{n_{0},k_0}=v_0$. Then we get the subsequence $(u_{n_0,k})_{n_0}$. Thus the $k_0$ coefficient of each element of the sequence is constant. If we apply the same construction we did for the $k_0$ coefficient of $(u_{n,k})_n$ to the $k_0+1$ coefficient of $(u_{n_0,k})_n$ we get a subsequence of $(u_{n,k})_n$ where the $k_0$ and $k_0+1$ coefficients of each element of the subsequence are constant. By doing the same reasoning we can construct subsequence of $(u_{n,k})_n$ whose coefficients stabilise one after another, this diagonal subsequence converges. Hence that sequence admits a convergent subsequence.
\end{proof}
\begin{cor}\label{cor:compact}
    The set $B=\left\{(R_1,\dotsc ,R_r) \in K_\infty^r \mid  \max_{1\leq i\leq r}|R_i|=1 ,\forall i\in \left\{1,\dotsc ,r\right\}\right\}$ is compact.
\end{cor}
\begin{proof}
    Let $j\in\left\{1,..,r\right\}$ and $B_j=\left\{(R_1,\dotsc ,R_r) \in K_\infty^r \mid  \max_{1\leq i\leq r}|R_i|=|R_j|=1 ,\forall i\in \left\{1,\dotsc ,r\right\}\right\}$.
    Since every sequence in $B_j$ is bounded, by Proposition \ref{pro:bounded_subconverge} it admits a convergent subsequence whose limit is in $B_j$ as the norm of the $j$-th coordinate is constant. Hence $B_j$ is compact. Furthermore, since $B=\cup_{1\leq j\leq r}B_j$, $B$ is compact.
\end{proof}
\begin{rem}\label{rem:compact}
    Corollary \ref{cor:compact} also implies that finite radius balls of $K_\infty$ are compact.
\end{rem}

\begin{thm}\label{thm : norm1}
    Let $\alpha\in \bar{\mathbb{F}}_q \subset \mathbb{\mathbb{C}_\infty}$ be such that the minimal polynomial of $\alpha$ over $\mathbb{F}_q$ has degree $n\in\mathbb{N}\setminus\left\{0,1\right\}$. Then, we have, for all $\beta_0,\dotsc ,\beta_{n-1}\in K_\infty$, \[\left|\sum_{j=0}^{n-1}\beta_j\alpha^j\right|=\max_{j}(\left|\beta_j\right|).\]
\end{thm}
\begin{proof}
    Let $\beta_0,\dotsc ,\beta_{n-1} \in K_\infty $ such that  $\beta_i=\sum_{k\geq k_0} b_{i,k}\left(\frac{1}{T}\right)^{k}$, and at least one of the elements of $(b_{i,k_0})_i$ is non-zero which implies that there is an $i_{k_0}$ such that $\left|\left( \frac{1}{T} \right)^{k_0}\right|=\left|\beta_{i_{k_0}}\right|\geq\left|\beta_{j}\right|$ for $0\leq j \leq n-1$.
    We have
    \[ \sum_{i=0}^{n-1}\beta_i\alpha^i=\sum_{i=0}^{n-1}\left(\sum_{k\geq k_0} b_{i,k}\left(\frac{1}{T}\right)^{k}\right)\alpha^i\
    =\sum_{k\geq k_0}\left(\left(\sum_{i=0}^{n-1} \alpha^ib_{i,k}\right)\left(\frac{1}{T}\right)^{k}\right). \]
Since the $\alpha^i$ are $\mathbb{F}_q$-linearly independent, for a fixed $k$, if one of the $(b_{i,k})_i$ is non-zero then $\sum_{i=0}^{n-1} \alpha^ib_{i,k}$ is non-zero. Hence, since at least one of the $(b_{i,k_o})_i$ is non-zero, we have $\sum_{i=0}^{n-1} \alpha^ib_{i,k}\neq 0$.
Thus \[\left|\sum_{i=0}^{n-1}\beta_i\alpha^i\right|=\left|\left(\sum_{i=0}^{n-1} \alpha^ib_{i,k_0}\right)\left( \frac{1}{T}\right)^{k_0}\right|.\] Furthermore, since the elements of $\bar{\mathbb{F}_q}$ have absolute value one, we have
\[\left|\sum_{i=0}^{n-1}\beta_i\alpha^i\right|=\left|\left( \frac{1}{T}\right)^{k_0}\right|=\left|\beta_{i_{k_0}}\right|=\max_{j}\left|\beta_j\right|.\]
\end{proof}
\begin{pro}\label{pro:surjective}
    if $f$ is an entire non-constant function on $\mathbb{C}_\infty $, then the equation $w=f(z)$ always has a solution in $z\in \mathbb{C}_\infty$ \cite[Proposition 2.13]{Goss1998}.
\end{pro}

\chapter{Goss Polynomial}
\section{Lattice}
\begin{defn}
    An $A$-lattice $\Lambda$ of $\mathbb{C}_\infty$ is a finitely generated $A$-submodule such that the intersection $\Lambda\cap B$ is finite for any bounded open subset $B$ of $\mathbb{C}_\infty$ of finite diameter.
    We say that $\Lambda$ is of rank $r$ if $\Lambda$ is free of rank $r$ as an $A$-module.
\end{defn}
\begin{exa}
    Let $z\in \Omega$. We have $\Lambda_z:= zA+A$ is an $A$-lattice of rank $2$.
\end{exa}

\section{Exponential function}

\begin{pro}\label{pro:finite_sum-element_q^i}
    Let S be an $\mathbb{F}_q$-vector space contained in $\mathbb{C}_\infty$ such that $S=\text{span} (\omega_1,\dotsc ,\omega_n)$, such that the $\omega_i$ are $\mathbb{F}_q$-linearly independent, for all $i\in \left\{1,\dotsc ,n\right\}$ $\omega_i\in \mathbb{C}_\infty$. Suppose $\deg (\omega_i)\leq\deg (\omega_j)$ for $i<j$, where $\deg=\log_q|.|$. We have   
    \[\prod_{\substack{a\in S \\\deg(a)\leq \deg(\omega_n)}}(a-X)=\sum_{i=0}^{n}\ d_iX^{q^i} \text{ for some } d_i\in \mathbb{C}_\infty.\]
\end{pro}
\begin{proof}
    By induction, set $\displaystyle{P_n(X)=\prod_{\deg(a)\leq \deg(\omega_n)}(a-X)}$. We have 
    \[\displaystyle{P_0(X)=\prod_{\substack{a\in S \\ \deg(a)\leq \deg(\omega_0)}}(a-X)=\prod_{a\in\mathbb{F}_q}(a\omega_0-X).}\] Therefore, \[\displaystyle{P_0=X\omega_0^{q-1}-X^q}\].
    Now suppose \[\displaystyle{P_{n-1}(X)=\prod_{\substack{a\in S \\\deg(a)\leq \deg(\omega_{n-1})}}(a-X)=\sum_{i=0}^{n-1}\ d_iX^{q^i}}.\]    
    We have  \[\displaystyle{P_{n}(X)=\prod_{\substack{a\in S \\\deg(a)\leq \deg(\omega_n)}}(a-X)=\prod_{c\in\mathbb{F}_q}\prod_{\substack{b\in S \\\deg(b)\leq {\deg(\omega_{n-1})}}}(c\omega_{n}+b-X)}\]     
    Since $\displaystyle{\prod_{\substack{b\in S \\\deg(b)\leq \deg(\omega_{n-1})}}(c\omega_n+b-X)=P_{n-1}(X-c\omega_n)}$, we have    \[P_n(X)=\prod_{c\in\mathbb{F}_q}P_{n-1}(X-c\omega_n).\] By our induction hypothesis, the powers of $X$ in $P_{n-1}$ are of the form $q^i$, so $P_{n-1}$ is $\mathbb{F}_q$-linear so $$P_{n-1}(X-c\omega_n)=P_{n-1}(X)-cP_{n-1}(\omega_{n}).$$ We then have $$P_n(X)=\prod_{c\in\mathbb{F}_q}(P_{n-1}(X)-cP_{n-1}(\omega_{n}))=\left(P_{n-1}(X)\right)^q-P_{n-1}(X)(P_{n-1}(\omega_{n}))^{q-1}$$

    hence $$\prod_{\substack{a\in S\\\deg(a)\leq \deg(\omega_n)}}(a-X)=P_n(X)=\sum_{i=0}^{n}\ d_iX^{q^i}$$
\end{proof}

\begin{cor}\label{cor:infinite_sum_q^i}
    With the same notation as above, we have $$X\prod_{\substack{a\in S\setminus\left\{0\right\} \\\deg(a)\leq \deg (\omega_n)}}(1-\frac{X}{a})=\sum_{i=0}^{n}\alpha_iX^{q^i}$$ for some $\alpha_i\in \mathbb{C}_\infty$.
\end{cor}
\begin{proof}
    The result is immediate from Proposition \ref{pro:finite_sum-element_q^i}.
\end{proof}

\begin{defn}\cite{Gekeler1986}
    Let $\Lambda=\omega_1A+\dotsb +\omega_rA$. The exponential function $e_\Lambda$ associated with lattice $\Lambda $ is defined as $e_{\Lambda}(z)=z\prod_{\lambda\in\Lambda \setminus \left\{0\right\}}\left(1-\frac{z}{\lambda}\right)$. 
\end{defn}
\begin{pro}\label{pro:e_propreties}With the notation from above, we have 
\begin{enumerate}[label=(\roman*)]
    \item  the product converges uniformly on every bounded subset of $\mathbb{C}_\infty$
    
    \item$e_{\Lambda}(z) = \sum_{i\geq 0}\alpha_iz^{q^i}$ where $\alpha_i= \lim_{n\to \infty}\alpha_i^{(n)} $ and 
    $$\alpha_i ^{(n)}=\sum_{\substack{\left\{\lambda_{j_1},\dotsc ,\lambda_j{_{q^i-1}}\right\}\subset \Lambda\setminus\left\{0\right\}\\ j_1,\dotsc ,j_{q^i-1}\text{ distinct}\\  \deg(\lambda_{j_h})\leq n \text{ $\forall h$}}} \frac{1}{\lambda_{j_1}\dotsc \lambda_{j_{q^i-1}}}$$
    
    \item as a formal series $e_\Lambda^{-1}(z)=\sum_{\lambda \in \Lambda}\frac{1}{z-\lambda}$

    \item $e_\Lambda(z)$ is analytic in $z$ on $\Omega$.
\end{enumerate}

\end{pro}
\begin{proof}
    (i) By ordering the product by the degree of the $\lambda\in\Lambda\setminus \left\{0\right\}$, if we take any $r\in \mathbb{R_+}$, at some point in the product, we will have $|\frac{r}{\lambda}|<1$. hence  $|e_\Lambda(z)|$ is bounded by some $M_r$ (depending only on $r$ which is fixed).
    If we consider the sequence $e^{(n)}_\Lambda(z)=z\prod_{\substack{\lambda\in\Lambda\setminus \left\{0\right\}\\ \deg(\lambda)\leq n}}\left(1-\frac{z}{\lambda}\right)$, for $m>n_0$ we have 
    
    $$|e^{(m)}_\Lambda(z)-e^{(n_0)}_\Lambda(z)|=|e^{(n_0)}_\Lambda(z)(\prod_{n_0<\deg\lambda\leq m}(1-\frac{z}{\lambda})-1)|\leq M_r|(\prod_{n_0<\deg\lambda\leq m}(1-\frac{z}{\lambda})-1)|$$
    
    if we take $n_0$ such that $q^{n_0}> \max (r,1)$ we have $|(\prod_{n_0<\deg\lambda\leq m}(1-\frac{z}{\lambda})-1)|\leq \frac{\max(r,1)}{q^{n_0}}$
    
hence $|(\prod_{n_0<\deg\lambda\leq m}(1-\frac{z}{\lambda})-1)|\to0$ as $n_0\to \infty$ so $e^{(n)}_\Lambda(z)$ is a uniform Cauchy sequence on the centred disk of radius r and $(i)$ follows from that
    (ii). We get from Corollary \ref{cor:infinite_sum_q^i} that $e_{\Lambda}(z) = \sum_{i\geq 0}\alpha_iz^{q^i}$ and $$\alpha_i=\sum_{\substack{\left\{\lambda_{j_1},\dotsc ,\lambda_j{_{q^i-1}}\right\}\subset \Lambda\setminus\left\{0\right\}\\ j_1,\dotsc ,j_{q^i-1}\text{ distinct}}} \frac{1}{\lambda_{j_1}\dotsc \lambda_{j_{q^i-1}}}.$$
     We have that $\alpha_i$ is the limit of $$\alpha_i ^{(n)}=\sum_{\substack{\left\{\lambda_{j_1},\dotsc ,\lambda_j{_{q^i-1}}\right\}\subset \Lambda\setminus\left\{0\right\}\\ j_1,\dotsc ,j_{q^i-1}\text{ distinct}\\  \deg(\lambda_{j_h})\leq n \text{ $\forall h$}}} \frac{1}{\lambda_{j_1}\dotsc \lambda_{j_{q^i-1}}}$$
which shows the convergence.

    (iii) from (ii) and since $\alpha_0=1$, by taking the formal derivative of $e_\Lambda(z)$, we have $e_\Lambda '(z)=1$ however, from the product, we have $e_\Lambda ' (z)=\prod_{\lambda\in\Lambda \setminus \left\{0\right\}}\left(1-\frac{z}{\lambda}\right)-\sum_{\beta\neq 0}\frac{1}{\beta}z\prod_{\substack{\lambda\in\Lambda\setminus \left\{0\right\}\\ \lambda \neq \beta}}\left(1-\frac{z}{\lambda}\right)$ then
    \[ \frac{1}{e_\Lambda(z)}=\frac{e_\Lambda'(z)}{e_\Lambda(z)}=\sum_{\lambda\in\Lambda } \frac{1}{z-\lambda} \]
    (iv) it follows from (i) ($e_\Lambda(z)$ converges uniformly locally) and (ii). 
   \end{proof}

\begin{defn}\cite{Gekeler1986}
Let $a\in A$. Consider the following commutative diagram:
\[
\begin{tikzpicture}[>=stealth, node distance=1cm and 2cm]
    \node (A1) {$0$};
    \node (A2) [right=of A1] {$\Lambda$};
    \node (A3) [right=of A2] {$C$};
    \node (A4) [right=of A3] {$C$};
    \node (A5) [right=of A4] {$0$};

    \node (B1) [below=of A1] {$0$};
    \node (B2) [right=of B1] {$\Lambda$};
    \node (B3) [right=of B2] {$C$};
    \node (B4) [right=of B3] {$C$};
    \node (B5) [right=of B4] {$0$};

    \draw[->] (A1) -- (A2);
    \draw[->] (A2) -- node[above] {} (A3);
    \draw[->] (A3) -- node[above] {$e_\Lambda$} (A4);
    \draw[->] (A4) -- (A5);

    \draw[->] (B1) -- (B2);
    \draw[->] (B2) -- (B3);
    \draw[->] (B3) -- node[above] {$e_\Lambda$} (B4);
    \draw[->] (B4) -- (B5);

    \draw[->] (A2) -- node[left] {$a$} (B2);
    \draw[->] (A3) -- node[left] {$a$} (B3);
    \draw[->] (A4) -- node[right] {$\Phi_a^\Lambda$} (B4);
\end{tikzpicture}
\]
Here $a$ represents the multiplication by $a$,$\begin{aligned}\Phi^\Lambda:A &\to C\left\{\tau\right\}\\ a&\mapsto \Phi_a^\Lambda\end{aligned}$  is a morphism from $A$ to the ring of twisted polynomials $C\left\{\tau\right\}$ such that $\Phi_a^\Lambda$, by the commutative diagram, satisfies $\Phi_a^\Lambda(e_\Lambda(z))=e_\Lambda(az)$. Such $\Phi^\Lambda$ are called Drinfeld modules and their rank is the rank of the associated lattice $\Lambda$ and with respect to $\Phi$.

\end{defn}
\begin{pro}\label{pro:module_rank_degree}
  \cite[ Theorem 4.3.1]{Goss1998}  Let $\Phi^{\Lambda}$  be a Drinfeld module of rank $r$. Then, we have $\Phi_a^{\Lambda}(z)=az+l_1(a,\Lambda)z^q+\dotsb+l_{r.deg(a)}(a,\Lambda)z^{q^{r.deg(a)}}$.
\end{pro}
\begin{proof}
     The following is mostly adapted from \cite{Goss1998}. By expanding the left-hand side of the equality $\Phi^{\Lambda}_a(e_{\Lambda}(z))=e_{\Lambda}(az)$, we see that $\Phi_a^{\Lambda}(z)$ is a power series with only the $q^{i}$-th coefficient being non-zero. Therefore, the same holds for $\Phi_a(z)$; otherwise there would be a non-zero $mq^i$-th coefficient in $e_{\Lambda}(az)$.
     We now have to prove that \begin{equation} \label{eq:e_equation}        
     e_\Lambda(ax)=ae_{\Lambda}(x)\prod_{0\neq\alpha\in a^{-1}\Lambda/\Lambda}\left(1-\frac{e_{\Lambda}(x)}{e_\Lambda(\alpha)}\right).
     \end{equation}
     
     Denote $P(x)=x\prod_{0\neq\alpha\in a^{-1}\Lambda/\Lambda}\left(1-\frac{x}{e_\Lambda(\alpha)}\right)$.     Since $a^{-1}\Lambda/\Lambda$ is an $\mathbb{F}_q$ vector space, in particular finite since it is a quotient of lattice, we have by Proposition \ref{pro:finite_sum-element_q^i}, that $P(x)$ is an $\mathbb{F}_q$-linear polynomial with only non-zero coefficients being the $q^i$-th coefficient and $P'(x)=1$. Since $aP(e_\Lambda(x)) $ and $e_\Lambda (ax)$ have the same set of zeros and both of their derivative is $a$ (no double roots), their quotient never vanishes. Since that quotient is entire, by \ref{pro:surjective} it is constant. Therefore they are the same. Since we have the isomorphism $a^{-1}\Lambda/\Lambda\cong \bigoplus_{i=1}^{r}A/(a)$, we get $\deg\Phi_a(z)=q^{r\deg a}$.
     \end{proof}
\begin{exa}
    In the proof of Proposition \ref{pro:pi}, we show that $e_C$ is the exponential associated to the lattice $\tilde{\pi}A$ which means $e_C(z)=e_{\tilde{\pi}A}(z)$, where $\tilde\pi A $ is the kernel of $e_C$. The Drinfeld module associated to $e_{\tilde{\pi}A}(z)$ is called the Carlitz module $\rho$, defined by $\rho_T=T+\tau$.
\end{exa}
\section{Goss polynomial}
Let f be a polynomial such that $f(X) = X^n+a_1X^{n-1}+\dotsb +a_{n-1}X+a_n$. Denote by $\lambda_i$ for $i\in \left\{1,\dotsc ,n\right\}$ its roots on $\mathbb{C}_\infty$ and $S_k=\sum_{i=0}^n\lambda_i^k$.
We have the following Theorem.
\begin{thm}{(Newton’s identities)}
   For $k\leq n$ $\sum_{i=0}^{k-1}a_iS_{k-i} \,+ ka_k = 0$ with $a_0=1$ .
   for $k > n $ $\sum_{i=0}^{n}a_iS_{k-i}=0$ 
\end{thm}
\begin{proof}
    Set $e_k=e_k(\lambda_1,\dotsc ,\lambda_n)=\sum_{1\leq j_1<\dotsc <j_k\leq n}\lambda_{j_1}\dotsc \lambda_{j_k}$ (the sum of all possible products of $k$ elements of the set of roots of f) and $e_k(\hat{\lambda_t})=\sum_{\substack{1\leq j_1<\dotsc <j_k\leq n\\j_s\neq t \,\forall j_s}}\lambda_{j_1}\dotsc \lambda_{j_k}$ (the sum of $k$ elements of the set of root without $\lambda_t$)
    we have 
    \allowdisplaybreaks
    \begin{align*}
        e_k(\lambda_1,\dotsc ,\lambda_n)&=\lambda_ie_{k-1}(\hat\lambda_i)+e_{k}(\hat\lambda_i)\\
        &=\lambda_ie_{k-1}-\lambda_i^2e_{k-2}(\hat\lambda_i)+e_{k}(\hat\lambda_i)\\
        &=\lambda_ie_{k-1}-\lambda_i^2e_{k-2}+\lambda_i^3e_{k-3}(\hat\lambda_i)+e_{k}(\hat\lambda_i)\\
        & \vdots\\
        &=\lambda_ie_{k-1}-\lambda_i^2e_{k-2}+\lambda_i^3e_{k-3}+\dotsb+(-1)^{j+1}\lambda_i^je_{k-j}+\dotsb+\lambda_i^k+ e_{k}(\hat\lambda_i)\\
        e_k(\lambda_1,\dotsc ,\lambda_n)&=\sum_{j=1}^k(-1)^{j+1}\lambda_i^je_{k-j} + e_{k}(\hat\lambda_i).
    \end{align*}
    Then, we have
    \begin{align*}
        ne_k(\lambda_1,\dotsc ,\lambda_n)&=\sum_{i=1}^ne_k(\lambda_1,\dotsc ,\lambda_n)\\
        &=\sum_{i=1}^n\left(\sum_{j=1}^k(-1)^{j+1}\lambda_i^je_{k-j} + e_{k}(\hat\lambda_i)\right)\\
        ne_k(\lambda_1,\dotsc ,\lambda_n)&=\sum_{j=1}^k(-1)^{j+1}S_je_{k-j} + \sum_{i=1}^ne_{k}(\hat\lambda_i).
    \end{align*}
    Now if we compare the sum $e_k(\lambda_1,\dotsc ,\lambda_n)$ and $\sum_{i=1}^ne_{k}(\hat\lambda_i)$ we can see that the terms in $e_k(\lambda_1,\dotsc ,\lambda_n)$ are of the form  $e_{k}(\hat\lambda_{j_1},\dotsc ,\hat\lambda_{j_n-k})$ (a product that does not contain  $\lambda_{j_1},\dotsc ,\lambda_{j_n-k}$ for some $\lambda_{j_1},\dotsc ,\lambda_{j_n-k}$) and that term is exactly in the sum $e_{k}(\hat\lambda_{j_s})$ for  all $j_s$ in $\left\{\lambda_{j_1},\dotsc ,\lambda_{j_n-k}\right\}$. Therefore, we have 
    $\sum_{i=1}^ne_{k}(\hat\lambda_i)=(n-k)e_k(\lambda_1,\dotsc ,\lambda_n)$. Hence   
    \begin{align*}
    ne_k(\lambda_1,\dotsc ,\lambda_n)&=\sum_{j=1}^k(-1)^{j+1}S_je_{k-j} +  (n-k)e_k(\lambda_1,\dotsc ,\lambda_n)\\ ke_k(\lambda_1,\dotsc ,\lambda_n)&=\sum_{j=1}^k(-1)^{j+1}S_je_{k-j}
     \end{align*}
     and by noticing that $(-1)^{j+1}e_{k-j}=(-1)^{k+1}a_{k-j}$ we have the first identity.

To prove the second identity, we just have to use the first identity for $n+k$ roots, where the last $k$ roots are set to be zero.
 \end{proof}

We can generalise $S_k$ to power series, if we first suppose $\Lambda$ is finite of dimension $m$ over $\mathbb{F}_q$ take $e_\Lambda(X-z)$ which has $\left\{z+\lambda \mid \lambda \in \Lambda\right\}$ as set of zeros, we define $\tilde{f}(X)=(e(X^{-1}-z))X^{q^m}$ ``the inverse polynomial'' (the coefficient $a_i$ permutate with $a_{m-i}$) of $f(X)=e_\Lambda(X-z)=e^{-1}_\Lambda(z) \tilde{f}(X)$. We have $$\tilde{f}(X)=X^{q^m}e(z)+X^{q^m}e(X^{-1})=e(z)X^{q^m}+\sum_{i=0}^m\alpha_iX^{q^m-q^i}=t_\Lambda^{-1}(X^{q^m}+t_\Lambda\sum_{i=0}^m\alpha_iX^{q^m-q^i}).$$ Thus $f(X)=X^{q^m}-t_\Lambda\sum_{i=0}^m\alpha_iX^{q^m-q^i}$ So  with set of zero being $\left\{(z+\lambda)^{-1} | \lambda \in \Lambda\right\}$. So, by defining $S_{k,\Lambda}=\sum_{\lambda \in \Lambda}\frac{1}{(z+\lambda)^k}$ the set of zero of $f(X)$, by newton’s identity $\displaystyle S_{k}=t_\Lambda\sum_{\substack{i\\k-q^i\geq0}}a_iS_{k-q^i}$ where $a_0=1$ and the $a_i$ are the $q^i$-th coefficients of $e_\Lambda$. Furthermore, since the sum $S_k$ converges for, (over an infinite lattice)  we can take the limit and generalise the identity for an infinite lattice.
\begin{rem}
    From Proposition \ref{pro:e_propreties}, we have the following equality  
    $S_{1,\Lambda}(X)=\frac{1}{e_\Lambda(X)}$ .
\end{rem}

\begin{pro}\label{pro:goss}\cite[Proposition 3.4]{Gekeler1988}
    Let $\Lambda$ be a $\mathbb{F}_q$-lattice in $\mathbb{C}_\infty$. There exists a polynomial $G_{k,\Lambda}$ with the following properties : 
    \begin{enumerate}[label=(\roman*)]

    \item   $S_{k,\Lambda}(X)=G_{k,\Lambda}(S_{1,\Lambda}(X))$, and for $z\in \Omega$ ,$S_{k,\Lambda}(z)=G_{k,\Lambda}(t_\Lambda(z))$ where $t_\Lambda(z)=S_{1,\Lambda}(z)$
    
    \item  $G_{k,\Lambda}(X)=X(G_{k-1,\Lambda}+\alpha_1G_{k-q,\Lambda}+\dotsb+\alpha_iG_{k-q^i,\Lambda}+\dotsb )\,,k-q^{i}\geq0$, $\alpha_i$ are the $q^i$-th coefficients of $e_\Lambda$;
    
    \item $G_{k,\Lambda}$ is monic of degree k ;
    
    \item  $G_{k,\Lambda}(0) = 0$;
    
    \item   $k \leq q \Longrightarrow G_{k,\Lambda}=X^k $;
    
    \item  $G_{pk,\Lambda}=(G_{k,\Lambda})^p,\,p=\text{char}(\mathbb{F}_q)$;
    
    \item $X^2G_{k,\Lambda}'(X)=kG_{k+1,\Lambda}$.
    \end{enumerate}
\end{pro}

\begin{pro}\label{pro:Gk_coefficient}\cite[Proposition 3.10]{Gekeler1988}
    With the previous notation, if $k=q^j-1$, we have $$G_{k,\Lambda}=\sum_{0\leq i< j}\beta_iX^{q^j-q^i}$$ where $\beta_i$ are the coefficients of $\log_\Lambda $.
\end{pro}

\chapter{Expansion of rank-\texorpdfstring{$2$}{2} Eisenstein series}
We now apply the theory developed in the two previous chapters to compute explicit expansion of rank-$2$ Eisenstein series and give new results on their zero locations
\section{Carlitz exponential}
\begin{pro}\label{pro:pi}
    Let $e_C$ an endomorphism of $\mathbb{C}_\infty$ defined by $e_C(z)=\sum_{i=0}^\infty \frac{z^{q^i}}{D_i}$. Then, we have $e_C(z)=z\prod_{0\neq a\in\tilde\pi A}\left(1-\frac{z}{a}  \right)$, where $\tilde{\pi}^{q-1}$ is $K_\infty$-rational in particular $$\tilde{\pi}^{q-1}=-\left(T^q-T\right)\sum_{\substack{0\neq a \in A\\\text{$a$ monic}}}\frac{1}{a^{q-1}}.$$
\end{pro}

\begin{proof}
    We have $e_C$ is an $\mathbb{F}_q$-linear map and $$e_C(Tz)=\sum_{i=0}^\infty \frac{T^{q^i}z^{q^i}}{D_i}=\sum_{i=0}^\infty \frac{T^{q^i}z^{q^i}}{D_i}-T_ec(z)+Te_C(z).$$
    So, $$e_C(Tz)=\sum_{i=0}^\infty \frac{(T^{q^i}-T)z^{q^i}}{D_i}+Te_C(z)=\sum_{i=0}^\infty \frac{[i]z^{q^i}}{D_i}+Te_C(z)$$.
    Since $D_i=[i]D_{i-1}^q$ we have 
    \[ e_C(Tz)=\sum_{i=1}^\infty \frac{z^{q^i}}{D_{i-1}^q}+Te_C(z)=\sum_{i=1}^\infty \left(\frac{z^{q^{i-1}}}{D_{i-1}}\right)^q+Te_C(z)=e_C(z)^q+Te_C(z). \]

    Therefore, $e_C$ is the exponential associated to the Carlitz module $\rho$ defined by $\rho_T=T+\tau$. So, there is a lattice $\Lambda $ such that $e_C=e_\Lambda$. Since the Carlitz module is a polynomial in $\tau$ of degree one. We have from Proposition \ref{pro:module_rank_degree},  that the lattice $\Lambda$ is of rank one which means that there exists a $\tilde\pi$ such that $\Lambda=\tilde\pi A$.
    From the equality $e_{\tilde\pi A}(z)=e_C(z)$ we get 

    $$\frac{e_C(z)}{z}=\prod_{0\neq a\in A}\left( 1-\frac{z}{\tilde\pi a} \right)=\prod_{\text{a monic}}\prod_{s\in\mathbb{F}_q^*}\left( 1- \frac{z}{s\tilde\pi a}\right)=\prod_{\text{a monic}}\left(1-\frac{z^{q-1}}{(\tilde\pi a)^{q-1}}\right)$$.
    So, from the coefficient of $z^{q-1}$ on both sides , we have the equality
            $\frac{1}{T^q-T}=-\sum_{\text{a monic}}\frac{1}{\tilde\pi ^{q-1}a^{q-1}}$, so $\tilde\pi^{q-1}=-\left(T^q-T\right)\sum_{\text{a monic}}\frac{1}{a^{q-1}}$.
            Hence $\tilde\pi^{q-1}=-\left(T^q-T\right)\sum_{\substack{0\neq a \in A\\\text{$a$ monic}}}\frac{1}{a^{q-1}}$.
\end{proof}

\begin{pro}\label{pro:eA0}
    With the notation from above, we have :
    \begin{enumerate}[label=(\roman*)]
    \item  $e_A(X)=\tilde\pi^{-1}e_C(\tilde\pi X)$
    \item the $i$-th coefficient of $e_A$ is $\frac{\tilde\pi^{q^i-1}}{D_i}$
    \item $\displaystyle \left|\frac{\tilde\pi^{q^i-1}}{D_i}\right| = \begin{cases}
        1 & \text{if $i\in \left\{0,1\right\}$} \\
        c<1 & \text{for some $c$}
    \end{cases}$
    \end{enumerate}
\end{pro}
\begin{proof}
    For (i), We know that $e_C(\tilde\pi X)=e_{\tilde\pi A}(\tilde\pi X)=\tilde\pi e_A(X)$. For (ii) Since the $q^i$-th coefficient of $e_C$ is $\frac{1}{D_i}$ hence from (i) we get that the coefficient of $\frac{\tilde\pi^{q^i-1}}{D_i}$. For (iii) the case $i=0$ is evident so for $i>0$ from Proposition \ref{pro:pi} we get that $|\tilde\pi^{q^i-1}|=q^{q\frac{q^i-1}{q-1}}$ and $|D_i|=|\prod_{j=1}^i[T^{q^j}-T]^{q^{i-j}}|=q^{iq^i}$,
    hence $|\frac{\tilde\pi^{q^i-1}}{D_i}|=q^{q\frac{q^i-1}{q-1}-iq^i}=q^{\frac{q^{i+1}-q-iq^{i+1}+iq^i}{q-1}}=q^{\frac{(1-i)q^{i+1}-q+iq^i}{q-1}}$ thus this value is strictly less than  one for $i$ greater than $1$ and equal to 1 otherwise. 
\end{proof}

\begin{defn}
    the logarithm $\log_C$ (resp.$\log_\Lambda$)  associated to $e_C$ (resp.$e_\Lambda$) is defined by $\log_C(e_C(X))=X$ (resp.$\log_\Lambda(e_\Lambda(X))=X$), from Proposition \ref{pro:formal_inverse} we know that it exists as a formal power series.
\end{defn}

\begin{pro}\label{pro:e_A1}
    we have $\log_C(X)=\sum_{i\geq0}(-1)^i\frac{X^{q^i}}{L_i}$.
\end{pro}
\begin{proof}
    As a formal series, we know from Proposition \ref{pro:formal_inverse} that $\log_C$ exists, and it follows from Remark \ref{rem:Fq_sum_q^i} that it is linear and of the form $\sum_{i\geq 0}\beta_iX^{q^i}$ (because $e_C$ is of this form ) and we also have $Y=\log_C(e_C(Y))$ therefore $\beta_0\frac{1}{D_0}=1$ so we have $\beta_0=1$. 
    We have $\log_C(e_C(TY))=TY$ so $\log_C(Te_C(Y)+e_C(Y)^q)=TY$ by replacing $Y$ by $\log_C(X)$ and we have
    
    $\log_C(TX+X^q)=T\log_C(X)$ so $T\log_C(X)=\log_C(TX)+\log_C(X^q)$ 
    
    from that equation we get :
    
    $\beta_0=1$
    
    $T\beta_{i}=\beta_i T^{q^i}+\beta_{i-1}$ for $i\geq1$ hence $\beta_i=-(T^{q^i}-T)^{-1}\beta_{i-1}$,
    
    hence $\beta_i=(-1)^i\frac{1}{L_i}$,

    Thus $\log_C(X)=\sum_{i\geq0}(-1)^i\frac{X^{q^i}}{L_i}$, where $L_i=\prod_{j=1}^i[j]$  and $L_0=1$ .
\end{proof}
\begin{pro}\label{pro:log_A1}
    With the notation from above, we have :
    \begin{enumerate}[label=(\roman*)]
    \item $\log_A(X)=\tilde\pi^{-1}\log_C(\tilde\pi X)$
    \item the $i$-th coefficient of $\log_A$ is $(-1)^i\frac{\tilde\pi^{q^i-1}}{L_i}$
    \item $|\frac{\tilde\pi^{q^i-1}}{L_i}|=1$
    \end{enumerate}
\end{pro}
\begin{proof}
    (i) We have \begin{align*}
        \log_C(e_C(\tilde\pi X))&=\tilde\pi X\\
        \log_C(\tilde\pi e_A(X))&=\tilde\pi X\\
        \tilde\pi^{-1}\log_C(\tilde\pi e_A(X))&= X
    \end{align*}
    hence $\log_A(X)=\tilde\pi^{-1}\log_C(\tilde\pi X)$.\newline
    For (ii) since the coefficients of $\log_C$ are $(-1)^i\frac{1}{L_i}$ (ii) follows from (i).\newline
    For (iii) the case for $i=0$ is evident so if $i>0$, we have $|L_i|=|\prod_{j=1}^i(T^{q^j}-T)|=q^{\sum_{j=1}^iq^j}=q^{q\frac{1-q^i}{1-q}}$ thus $|-\frac{\tilde\pi^{q^i-1}}{L_i}|=1$.
\end{proof}
\section{t-expansion for the Eisenstein series associated to the full modular group}
\begin{defn}\cite{Gekeler1986}
    Let $z \in \Omega$. The norm of the "imaginary part" denoted by $|z|_i$, is defined by $|z|_i:=\inf_{x\in K_\infty}{|z-x|}$.
\end{defn}

For rank-$2$ Eisenstein series, just as for the classical Fourier expansion, we need an analytic parameter and the natural candidate that arises is $t(z)=e_C(\tilde\pi z)^{-1}$  that we defined above .

Now denote by $f(a)=\rho_a(X^{-1})X^{|a|}$, and $t_a(z)=t(az)=e_{L}^{-1}(\tilde{\pi}az)$. We have $t_a(z)=\frac{t^{|a|}}{f_a(t)}$ is a power series in $t_a$ and for $z$ large enough and $a\neq 0$, admits an expansion in $t$ with non-negative power.
\begin{defn}\cite{GEKELER2012127}
Denote $\mathcal{F}=\left\{z\in \Omega \middle| |z|=|z|_i\geq1\right\}$. $\mathcal{F}$ is called the fundamental domain and denote by  $\mathcal{F}_s=\left\{z\in \Omega \middle| |z|=|z|_i=q^s\right\}$ where $s\in \mathbb{Q}$.
\end{defn}

\begin{pro}\label{pro:imaginary0}
    Let $z\in \mathbb{C}_\infty$ and $0\neq m\in K_\infty$. Then, we have $|mz|_i=|m||z|_i$
\end{pro}
\begin{proof}
    We have $|mz|_i=\inf_{k\in K_\infty}|mz-k|=\inf_{k\in K_\infty}|m||z-\frac{k}{m}|=|m|\inf_{k'\in K_\infty}|z-k'|=|m||z|_i$
\end{proof}
\begin{pro}\label{pro:preimage}
    Let $\omega\in \mathbb{C}_\infty$ such that $|\omega|\geq1$. Then there exists $z\in \mathcal{F}$ such that $\omega=e_A(z)$; and if $|\omega|=1$, we have $|z|=1$.
\end{pro}
\begin{proof}
    from Proposition \ref{pro:surjective}, the map $z \mapsto e_A(z)\in\mathbb{C}_\infty$ is surjective so there exists a $z\in \mathbb{C}_\infty$ such that $\omega=e_A(z)$. Also, by local compactness (Remark \ref{rem:compact}), there is a $k\in K_\infty$ such that $|z-k|=|z|_i$. Furthermore, if we set $z_i=z-k$, we have $z=z_i+k$ ,then $\omega=e_A(z_i+k)$. Since $e_A$ is $A$-periodic , there is a $k'\in K_\infty$ such that $|k'|<1$ and  
    $e_A(z_i+k)=e_A(z_i+k')$. Hence, since $|\omega|\geq1$, we must have $|z_i|\geq1$. Thus, we have the pre-image $z-k+k'=z_i+k'\in \mathcal{F}$.
    Now, if $|\omega|=1$ and we had $|z_i+k'|\neq 1$ then we would have $|\omega|=1\neq |e_A(z_i+k')|$ by the product definition of $e_A$ and similarly as in the proof of Proposition \ref{pro:e_inequalities}. So, $|z_i+k'|= 1$
\end{proof}

\begin{defn}\cite{GEKELER2012127}
    Let $f:\mathbb{C}_\infty\to \mathbb{C}_\infty$. The spectral norm on $\mathcal{F}_s$ is defined by
\[ \left\|f\right\|_s=\sup_{z\in\mathcal{F}_s}|f(z)|. \]
\end{defn}
\begin{pro}\label{pro:imaginary}
    Let $\omega,z\in\mathbb{C}_\infty$ such that $|z|=|\omega|=|\omega|_i$ and $|z|_i<|z|$. Then $|\omega+z|=|\omega|$    
\end{pro}
\begin{proof}
    Since $|z|_i<|z|$, there is a $k\in K_\infty$ such that $|z-k|<|z|$. Furthermore, we have $|\omega+z|=|\omega+k+z-k|$ since $|z-k|<|z|$, $|k|=|z|=|\omega|$. Therefore, since $|\omega|=|\omega|_i$, we have $|\omega+k|=|\omega|=|z|>|z-k|$. Hence
    $|\omega+k+z-k|=|\omega|$. Thus $|\omega+z|=|\omega|$
\end{proof}
\begin{pro}\label{pro:e_inequalities}
    Let $z\in \mathbb{C}_\infty$ such that $|z|=|z|_i\geq1$ and $x,y \in \mathbb{F}_q(T)$. If $|x|<|y|$, we have $|e_A(xz)|<|e_A(yz)|$ and if $|x|=|y|$, we have $|e_A(xz)|=|e_A(yz)|$.
\end{pro}
\begin{proof}
Let $m\in K_\infty$. From Proposition \ref{pro:imaginary0}, we have  $|mz|_i=|m||z|_i$ and we also have, if $|a|=|mz|$, where $a\in A$. Then $|mz|=|mz|_i\leq|a-mz|\leq\max(|a|,|mz|)=|mz|$. Thus $|mz|=|mz-a|$. Therefore, 
    \[|e_{ A}(xz)|=|xz|_i\prod_{\substack{0\neq a \in A\\|a|\leq|xz|_i}}|\left(1-\frac{xz}{a}\right)|=|xz|_i\prod_{\substack{0\neq a \in A\\|a|\leq|xz|_i}}\frac{|xz|_i}{|a|}\]     and 
    \[|e_{ A}(yz)|=|yz|_i\prod_{\substack{0\neq a \in A\\|a|\leq|yz|_i}}|\left(1-\frac{yz}{a}\right)|=|yz|_i\prod_{\substack{0\neq a \in A\\|a|\leq|yz|_i}}\frac{|yz|_i}{|a|},\]
 as $|x||z|_i=|xz|_i$ and $|y||z|_i=|yz|_i$, we have $|xz|_i<|yz|_i$. So
$$|e_A(yz)|
= |yz|_i \cdot
  \underbrace{\prod_{\substack{0\neq a \in A\\ |a| \le |xz|_i}}\frac{|yz|_i}{|a|}}_{\text{each factor} > \frac{|xz|_i}{|a|}} \cdot\underbrace{\prod_{\substack{0\neq a \in A\\ |xz|_i < |a| \le |yz|_i}}\frac{|yz|_i}{|a|}}_{\text{each factor} \ge 1}\;>\;|e_A(xz)|.$$
And, if $|x|=|y|$, we have 
$$|e_A(xz)|=|xz|_i\prod_{\substack{0\neq a\in A\\|a|\leq|xz|_i}}\frac{|xz|_i}{|a|}=|yz|_i\prod_{\substack{0\neq a \in A\\|a|\leq|yz|_i}}\frac{|yz|_i}{|a|}=|e_A(yz)|,$$
    proving the Proposition.
\end{proof}
\begin{pro}
   Let $L=\tilde\pi A$ and define $E_k=E_{k,\Lambda}$  and $E_k(L)=\sum_{\lambda\in L\setminus\left\{0\right\}} \frac{1}{\lambda^k}$. Then, we have     $\tilde{\pi}^{-k}E_k(z)=E_k(L)-\sum_{a\text{ monic }}G_{k,L}(t_a)$.
\end{pro}
\begin{proof}
We have $\tilde{\pi}^{k} S_{k,L}(z)=\tilde{\pi}^{k}\sum_{ a_2\in A}\frac{1}{(z-\tilde{\pi}a_2)^k}$.  
     So \[\tilde{\pi}^kS_{k,L}(\tilde{\pi}(a_1z))=\sum_{a_2\in A}\frac{\tilde{\pi}^k}{(\tilde{\pi}a_1z-\tilde{\pi}a_2)^k}.\]
     Then \[\tilde{\pi}^k\sum _{a_1\in A}S_{k,L}(\tilde{\pi}(a_1z))=\sum_{(a_1,a_2)\in A^2}\frac{1}{(a_1z+a_2)^k}=E_k(z).\]
     But, from Proposition \ref{pro:goss}, we get $S_{k,L}(\tilde{\pi}x)=G_{k,L}(t(x))$.
     So $S_{k,L}(\tilde{\pi}(a_1z))=G_{k,L}(t(a_1z))$.
     Thus \[\tilde{\pi}^{-k}E_k(z)=E_k(L)+\sum_{\substack{a \in A \\ a\neq 0}}G_{k,L}(t_a).\]
     Furthermore, since for any $c\in \mathbb{F}_q^*$ $G_{k,L}(t_{ca})=S_{k,L}(\tilde\pi(caz))=S_{k,L}(\tilde\pi(az))=G_{k,L}(t_{a})$, 
     we have :
    \[\tilde{\pi}^{-k}E_k(z)=E_k(L)+|\mathbb{F}_q^*|\sum_{a\text{ monic }}G_{k,L}(t_a).\] 
    Hence \[\tilde{\pi}^{-k}E_k(z)=E_k(L)-\sum_{a\text{ monic }}G_{k,L}(t_a).\]
    Furthermore, since $t_a=\frac{t^{|a|}}{f_a(t)}$, we can get an explicit case of the expansion in $t$ by developing the expression.   
\end{proof}    
\section{t-expansion of rank-\texorpdfstring{$2$}{2} partial Eisenstein series for $\Gamma(\mathfrak{n})$}
\begin{defn}
    Let $k$ be a positive integer and $u=(\frac{u_1}{N},\frac{u_2}{N})\in \mathfrak{n}^{-1}A^2 - A^2$. The rank-$2$ partial Eisenstein series $E_u^{(k)}$ of weight $k$ for the congruence subgroup $\Gamma(\mathfrak{n})$ is defined as 
    $$E_u^{(k)}(z)=\sum_{\substack{(a_1,a_2)\in K^2 \\ (a_1,a_2)\equiv u \mod A}}\frac{1}{(a_1z+a_2)^k},$$ these series are modular forms for $\Gamma(\mathfrak{n})$ \cite{GEKELER2012127}.
\end{defn}
\begin{pro}
    With the same notation as above, the $t$-expansion of the partial Eisenstein series is given by
    $\tilde{\pi}^{-k}E_u^{(k)}(z)=\sum_{a \in A}G_{k,L}\left(t\left(\frac{u_2}{N}+\left(\frac{u_1}{N}+a\right)z\right)\right)$.
\end{pro}
\begin{proof}
    Let $(a_1,a_2)\in K^2$ such that $(a_1,a_2) \equiv u \mod A$. Then we have $(a_1,a_2)=u+(b_1,b_2)$ such that $(b_1,b_2)\in A^2$. So, 
    
    \[E_u^{(k)}(z)=\sum_{\substack{\left(b_1,b_2\right)\in A^2 }}\frac{1}{\left(\left(b_1+\frac{u_1}{N}\right)z+\left(b_2+\frac{u_2}{N}\right)\right)^k}.\]
    We also have $\tilde{\pi}^{k} S_{k,\Lambda}\left(z+\frac{u_2}{N}\right)=\tilde{\pi}^{k}\sum_{b_2\in A}\frac{1}{\left(z+\frac{u_2}{N}-\tilde{\pi}b_2\right)^k}$, where $\Lambda=L=\tilde{\pi}A$.      
    So, \[\tilde{\pi}^kS_{k,\Lambda}\left(\tilde{\pi}\left(\left(b_1+\frac{u_1}{N}\right)z+\frac{u_2}{N}\right)\right)=\sum_{b_2\in A}\frac{\tilde{\pi}^k}{\left(\tilde{\pi}\left(\left(b_1+\frac{u_1}{N}\right)z+\frac{u_2}{N}\right)-\tilde{\pi}b_2\right)^k}.\] 
    Then, $$\tilde{\pi}^k\sum _{a_1\in A}S_{k,\Lambda}\left(\tilde{\pi}\left(\left(a_1+\frac{u_1}{N}\right)z+\frac{u_2}{N}\right)\right)=\sum_{\left(b_1,b_2\right)\in A^2}\frac{1}{\left(\left(b_1+\frac{u_1}{N}\right)z+\frac{u_2}{N}+b_2\right)^k}=E_u^{(k)}(z).$$
    But from Proposition \ref{pro:goss}, we get $S_k(x)=G_{k,\Lambda}(t(x))$.      
    So \[S_k\left(\tilde{\pi}\left(\left(a_1+\frac{u_1}{N}\right)z+\frac{u_2}{N}\right)\right)=G_{k,\Lambda}\left(t\left(\left(a_1+\frac{u_1}{N}\right)z+\frac{u_2}{N}\right)\right).\]     
    Hence \[\tilde{\pi}^{-k}E_u^{(k)}(z)=\sum_{a \in A}G_k\left(t\left(\frac{u_2}{N}+\left(\frac{u_1}{N}+a\right)z\right)\right).\]
\end{proof}
\begin{rem}\label{rem:partial}
    $t(z)=\frac{1}{e_C(\tilde\pi z)}=\frac{\tilde\pi^{-1}}{e_A(z)}=\tilde\pi^{-1} t_A(z)$, we also have

    \[ G_{k,L}\left( t(z) \right)=G_{k,L}\left( \frac{1}{e_C(\tilde\pi z)} \right) = \sum_{b\in A}\frac{1}{(\tilde\pi z-\tilde \pi b)^k} = \tilde\pi^{-k}\sum_{b\in A}\frac{1}{( z- b)^k}=\tilde\pi^{-k}G_{k,A}\left(t_A(z) \right) \]
    $$E_u^{(k)}(z) = \sum_{a \in A}G_{k,A}\left(t_A\left(\frac{u_2}{N}+\left(\frac{u_1}{N}+a\right)z\right)\right)$$
\end{rem}
\begin{lem}\label{lem:partial_form}
    Let $0\neq n_1,n_2\in \mathfrak{n}$, an ideal of $A$, $a_1',a_1'' \in A$ and $a_2',a_2'' \in A$ such that $a_1'\equiv a_1'' \mod n_1$ and $a_2'\equiv a_2'' \mod n_2$. Set $u'=\left(\frac{a_1'}{n_1},\frac{a_2'}{n_2}\right)$ and ${u}''=\left(\frac{a_1''}{n_1},\frac{a_2''}{n_2}\right)$. Then $E_{u'}^{(k)}(z)=E_{u''}^{(k)}(z)$.
\end{lem}
\begin{proof}
    We know that $E_{u'}^{(k)}(z)=\sum_{\substack{(b_1,b_2)\in A^2 }}\frac{1}{\left(\left(b_1+\frac{a_1'}{n_1}\right)z+\left(b_2+\frac{a_2'}{n_2}\right)\right)^k}$.
    Furthermore, we know that $a_1'=m_1n_1+a_1''$ and $a_2'=m_2n_2+a_2''$ so $\frac{a_1'}{n_1}=\frac{a_1''}{n_1}+m_1$ and $\frac{a_2'}{n_2}=\frac{a_2''}{n_2}+m_2$ so :
\begin{align*}
    E_{u'}^{(k)}(z) &= \sum_{\substack{\left(b_1,b_2\right)\in A^2 }}\frac{1}{\left(\left(b_1+\frac{a_1''}{n_1}+m_1\right)z+\left(b_2+\frac{a_2''}{n_2}+m_2\right)\right)^k} \\
    E_{u'}^{(k)}(z)&=\sum_{\substack{\left(b_1,b_2\right)\in A^2 }}\frac{1}{\left(\left(b_1+\frac{a_1''}{n_1}\right)z+\left(b_2+\frac{a_2''}{n_2}\right)\right)^k}=E_{u''}^{(k)}(z).\end{align*}
\end{proof}
\begin{pro}\label{pro:partial_form}
    For a fixed ideal ${\mathfrak{n}}$ there are finitely many partial Eisenstein series of weight $k$. 
\end{pro}
\begin{proof}
    The result is immediate from Lemma \ref{lem:partial_form} since there are finitely many elements in $A$ modulo $n'$ for a fixed $n'$ and since $\mathfrak{n}$ is principal there exists a unique $n$ up to invertible element such that $\mathfrak{n}=(n)$ so the only possible choices for $n'$ are of the form $an$ where $a\in\mathbb{F}_q$ a set of finite cardinality
\end{proof} 
\begin{rem}\label{rem:finite_paetial}
    Lemma \ref{lem:partial_form} and Proposition \ref{pro:partial_form} imply that for the choice of partial Eisenstein series, we only need to choose $u\in\mathfrak{n^{-1}}A^2-A^2$ such that $u$ is a representative of a class in $\mathfrak{n^{-1}}\left( A/\mathfrak{n} \right)^2-\left( A/\mathfrak{n} \right)^2$ and $\deg(u) <0$.
\end{rem}
\begin{lem}\label{lem:log_valuation}\cite[Lemma 3.2]{GEKELER2012127}
Let $s\in \mathbb{N}$, $z\in \mathcal{F}_s$ $u_1,N\in A$ and $d_1,\delta$ their respective degree. We have 
\[ \log_q\left|e_A\left(\frac{u_1}{N}z\right)\right| = \begin{cases}
    (d_1+s-\delta), & s<\delta-d_1, \\
    q\frac{q^{s+d_1-\delta}-1}{q-1}, & s\geq \delta-d_1.\end{cases} \]
    We also have $\log_q|e_A\left( \frac{u_1}{N}z\right)|$ as a function of $z$ depends only on $s=\log_q|z|$ and regarded as a function of $s\in \mathbb{Q}_{\geq 0}$, it is linear on intervals $[i,i+1]\cap ]\mathbb{Q}_{\geq 0},i\in \mathbb{N}_{0}$.
\end{lem}
\begin{lem}\label{lem:zeros}
    \cite[Lemma 3.5]{GEKELER2012127}
    suppose that $f$ may be written as $f=f_p+f_c$ with a holomorphic $f_p$ on $\mathcal{F}_s$ and a complementary term $f_c$ that satisfies $||f||_s=||f_p||_s>||f_c||_s$ . Then, the number of zeros of $f$ on $\mathcal{F}_s$ (counted with multiplicity) agrees with the number of zeros of $f_p$ on $\mathcal{F}_s$.
\end{lem}
\begin{thm}\label{thm:gek_zero}
    \cite[Theorem 3.1]{GEKELER2012127}
    suppose that $u_1\neq 0$. For $i = 0, 1, 2,\dotsc$ the partial Eisenstein series $E_u^{(k)}$ has $\gamma_i(k)q^{i+1}$ zeros (counted with multiplicity) in $\mathcal{F}_{\delta-d_1+i}$ and no other zeros in $\mathcal{F}$.
    If $u_1 = 0$, $E_u^{(k)}$ has no zeros in $\mathcal{F}$. (where $\gamma_i(k)$ is defined as the number of zeros $x$ of $G_{k,A}$ such that $\log_q|x|=q\frac{q^i-1}{q-1}$)
\end{thm}

\section{Results on zero locations for non-principal congruence subgroups}

Similarly to the congruence subgroup $\Gamma(\mathfrak{n})$, where $\mathfrak{n}=(N)$, we would like to construct partial Eisenstein series modular for $\Gamma'=\left\{\gamma\in \operatorname{GL}(2,A)\middle| \gamma\equiv \begin{pmatrix}a&0\\0&d\end{pmatrix} \left(\mod\mathfrak{n}\right) \text{ and }a,d\in \mathbb{F}_q^*\right\}$.  

A natural candidate is $S^{(k)}_{\left(\frac{u_1}{N},\frac{u_2}{N}\right)}(z)=\sum_{s \in \mathbb{F}_q^*} E^{(k)}_{\left(s\frac{u_1}{N},\frac{u_2}{N}\right)}(z)$

\begin{thm}for $k$ of the form $q^h-1$, the series defined above is a modular form of weight $k$ and type $0$ for $\Gamma'=\left\{\gamma\in \operatorname{GL}(2,A)\middle| \gamma\equiv \begin{pmatrix}a&0\\0&d\end{pmatrix} \mod \mathfrak{n} \text{ and }a,d\in \mathbb{F}_q^*\right\}$
\end{thm}
\begin{proof}
As a finite sum of partial Eisenstein series, $S^{(k)}_{\left(\frac{u_1}{N},\frac{u_2}{N}\right)}$ is analytic and holomorphic at cusps, it remains to verify invariance by the slash operator.
Let $\gamma \in \Gamma'$. For $s\in \mathbb{F}_q^*$, we have 
{\small\begin{align*}
E^{(k)}_{\left(s\frac{u_1}{N},\frac{u_2}{N}\right)}(\gamma\cdot z)&=\sum_{\substack{(b_1,b_2)\in A^2 }}\frac{1}{\left(\left(b_1+s\frac{u_1}{N}\right)\gamma\cdot z+\left(b_2+\frac{u_2}{N}\right)\right)^k}\\
&=\sum_{\substack{(b_1,b_2)\in A^2 }}\frac{1}{\left(\left(b_1+s\frac{u_1}{N}\right)\frac{az+b}{cz+d}+\left(b_2+\frac{u_2}{N}\right)\right)^k}\\
&=(cz+d)^k\sum_{\substack{(b_1,b_2)\in A^2 }}\frac{1}{\left(\left(b_1+s\frac{u_1}{N}\right)\left(az+b\right)+\left(cz+d\right)\left(b_2+\frac{u_2}{N}\right)\right)^k}\\
&=(cz+d)^k\sum_{\substack{(b_1,b_2)\in A^2 }}\frac{1}{\left(\left(b_1+s\frac{u_1}{N}\right)az+\left(b_1+s\frac{u_1}{N}\right)b+\left(b_2+\frac{u_2}{N}\right)cz+\left(b_2+\frac{u_2}{N}\right)d\right)^k}\\
E^{(k)}_{\left(s\frac{u_1}{N},\frac{u_2}{N}\right)}(\gamma\cdot z)&=(cz+d)^k\sum_{\substack{(b_1,b_2)\in A^2 }}\frac{1}{\left(\left(\left(b_1+s\frac{u_1}{N}\right)a+\left(b_2+\frac{u_2}{N}\right)c\right)z+\left(b_1+s\frac{u_1}{N}\right)b+\left(b_2+\frac{u_2}{N}\right)d\right)^k}
\end{align*}}

since  $a=a_0N+a_*$ and $d=d_0N+d_*$, where $a_*,d_* \in \mathbb{F}_q^*$, we have
\allowdisplaybreaks
{\small\begin{align*}
E^{(k)}_{\left(s\frac{u_1}{N},\frac{u_2}{N}\right)}(\gamma\cdot z)&=\sum_{\substack{(b_1,b_2)\in A^2 }}\frac{(cz+d)^k}{\left(\left(\left(b_1+s\frac{u_1}{N}\right)\left(a_0N+a_*\right)+\left(b_2+\frac{u_2}{N}\right)c\right)z+\left(b_1+s\frac{u_1}{N}\right)b+\left(b_2+\frac{u_2}{N}\right)\left(d_0N+d_*\right)\right)^k} \\
&=(cz+d)^k\sum_{\substack{(b_1',b_2')\in A^2 }}\frac{1}{\left(\left(b'_1+sa_*\frac{u_1}{N}\right)z+\left(b_2'+d_*\frac{u_2}{N}\right)\right)^k}\text{, which, by factorising $d_*$ becomes}
\\
&=(cz+d)^k\sum_{\substack{(b_1',b_2')\in A^2 }}\frac{1}{\left(\left(\left(d_*^{-1}b'_1+d_*^{-1}a_*s\frac{u_1}{N}\right)z+\left(d_*^{-1}b_2'+\frac{u_2}{N}\right)\right)d_*\right)^k} \\
&=(cz+d)^k\sum_{\substack{(b_1'',b_2'')\in A^2 }}\frac{1}{\left(\left(b''_1+d_*^{-1}a_*s\frac{u_1}{N}\right)z+\left(b_2''+\frac{u_2}{N}\right)\right)^k} \quad \text{since $k=q^h-1$}\\
E^{(k)}_{\left(s\frac{u_1}{N},\frac{u_2}{N}\right)}(\gamma\cdot z)&=(cz+d)^kE^{(k)}_{\left(d_*^{-1}a_*s\frac{u_1}{N},\frac{u_2}{N}\right)}(z)
\end{align*}}
therefore for $\Gamma$, the Möbius transformation or more precisely, slash operator permutes for $s\in \mathbb{F}_q^*$ the $E^{(k)}_{\left(s\frac{u_1}{N},\frac{u_2}{N}\right)}$ hence the sum $S^{(k)}_{\left(\frac{u_1}{N},\frac{u_2}{N}\right)}=\sum_{s \in \mathbb{F}_q^*} E^{(k)}_{\left(s\frac{u_1}{N},\frac{u_2}{N}\right)}$ is invariant under the slash operator for any matrix in $\Gamma'$ thus $S^{(k)}_{\left(\frac{u_1}{N},\frac{u_2}{N}\right)}$ is modular for $\Gamma'$.

\end{proof}

For $q=2$, or $u_1=0$ or $u_2=0$ this becomes an ordinary partial Eisenstein series already handled by Gekeler's theorem.

For this kind of series, we can assume that $|u_1|,|u_2|<|N|$ (Remark \ref{rem:finite_paetial})

We can easily see that $S^{(k)}_{\left(\frac{u_1}{N},\frac{u_2}{N}\right)}(z)=\sum_{s \in \mathbb{F}_q^*} \sum_{a \in A}G_k\left(t_A\left(\frac{u_2}{N}+\left(s\frac{u_1}{N}+a\right)z \right)\right)$

Gekeler's theorem for the location of zeros cannot be applied directly to this kind of modular form for the congruence subgroup defined above, but his method can serve as inspiration to state and prove a Theorem analogous to his for the location of zeros of the partial Eisenstein series defined above for the group $\Gamma$.

\begin{thm}\label{thm:zeros}
Let $q>2$, $k\in \mathbb{N}$ of the form $k=q^h-1$, $N\in A$ of degree $\delta$ and $(u_1,u_2)\in (A\setminus\left\{0\right\})^2$ with $\deg (u_1)=d_1<\delta,\deg (u_2)=d_2<\delta$. Write $\displaystyle S^{(k)}_{\left(\frac{u_1}{N},\frac{u_2}{N}\right)}(z)=\sum_{s \in \mathbb{F}_q^*} E^{(k)}_{\left(s\frac{u_1}{N},\frac{u_2}{N}\right)}(z)$.
Then,  zeros of $S^{(k)}$ on $\mathcal{F}$ lie on the regions
$\mathcal{F}_{d_2-d_1}$ (if $d_2\geq d_1$ otherwise no zero in that region) and $\mathcal{F}_{\delta-d_1}$, with multiplicities $(q^h-1)(q-2)$ and $q^{h}-q$ respectively.

In particular, one of these regions depends only on the relative degree $d_1$ and $d_2$ and is independent of $\delta=\deg N$.

This is in contrast to the individual partial Eisenstein series $E^{(k)}_u$ studied by Gekeler, whose zeros on $\mathcal{F}$ lie exclusively on the slices $F_{\delta-d_1+i}$ and therefore depend only on $\delta - d_1$.
\end{thm}
Before proving the above theorem, we have to prove the following  lemma and proposition:
\begin{lem}\label{lem:calculation}
    With the notation and hypothesis from Theorem \ref{thm:zeros},
    define
    \[G_{a,u_2}\left(e_A\left( \frac{u_1}{N}z \right)\right)=\sum_{s \in \mathbb{F}_q^*}G_{k,A}\left(t_{A}\left(\frac{u_2}{N}+s\frac{u_1}{N}z+az \right)\right). \] Setting $Y=e_A\left( \frac{u_1}{N}z \right)$, we have
    \[ G_{a,u_2}(Y)=-\frac{\left( \sum_{i=0}^{h-1}\beta_i  \left( e_{A}\left(\frac{u_2}{N}\right)+e_{A}(az) \right)^{q^h(q-2)+q^i}-\sum_{i=0}^{h-1}\beta_i Y^{q^{h}(q-2)+q^i} \right)}{\left( e_{A}\left(\frac{u_2}{N}\right)+e_{A}(az) \right)^{q^h(q-1)}-Y^{q^h(q-1)}} \]
    where $\beta_i$ is the $q^i$-th coefficient of $\log_A$  
\end{lem}
\begin{proof}
    \allowdisplaybreaks
First, from Proposition \ref{pro:Gk_coefficient}, we have \begin{align*}
    \sum_{s \in \mathbb{F}_q^*}G_{k,A}\left(t_{A}\left(\frac{u_2}{N}+s\frac{u_1}{N}z+az \right)\right)&=\sum_{s \in \mathbb{F}_q^*}\sum_{i=0}^{h-1}\beta_i\left( t\left(\frac{u_2}{N}+s\frac{u_1}{N}z +az\right) \right)^{q^h-q^i} \\
    \sum_{s \in \mathbb{F}_q^*}G_{k,A}\left(t_{A}\left(\frac{u_2}{N}+s\frac{u_1}{N}z+az \right)\right)&=\sum_{s \in \mathbb{F}_q^*}\sum_{i=0}^{h-1}\beta_i\left( \frac{1}{e_{A}\left(\frac{u_2}{N}\right)+se_{A}\left(\frac{u_1}{N}z\right)+e_{A}(az)} \right)^{q^h-q^i}
\end{align*}
where $\beta_i$ is the $q^i$-th coefficient of $\log_A$. 
Set $g_a(z)=e_{A}\left(\frac{u_2}{N}\right)+e_{A}(az)$.
We have 
\begin{align*}
    \sum_{s \in \mathbb{F}_q^*}G_{k,A}\left(t_{A}\left(\frac{u_2}{N}+s\frac{u_1}{N}z +az\right)\right)&=\sum_{s \in \mathbb{F}_q^*}\sum_{i=0}^{h-1}\beta_i\left( \frac{1}{g_a(z)+se_{A}\left(\frac{u_1}{N}z\right)} \right)^{q^h-q^i}.
\end{align*}
By setting $e_{A}(\frac{u_1}{N}z)=Y$, we have $G_{a,u_2}(Y)=\sum_{s \in \mathbb{F}_q^*}G_{k,A}\left(t_{A}\left(\frac{u_2}{N}+s\frac{u_1}{N}z+e_A\left(az\right)\right)\right)$ then
\begin{equation}
G_{a,u_2}(Y)=\sum_{s \in \mathbb{F}_q^*}\sum_{i=0}^{h-1}\beta_i\left( \frac{1}{g_a(z)+sY} \right)^{q^h-q^i}\label{eq:pol1}.
\end{equation}
We get : 
\begin{align*}
    G_{a,u_2}(Y)&=\sum_{s \in \mathbb{F}_q^*}\sum_{i=0}^{h-1}\beta_i\left( \frac{1}{g_a(z)+sY} \right)^{q^h} \left(g_a(z)+sY \right)^{q^i}.
\end{align*}
    We have \begin{align}
        G_{a,u_2}(Y)&=\frac{1}{\prod_{\substack{s\in \mathbb{F}_q^*}}\left(g_a(z)+sY \right)^{q^h}}\sum_{s \in \mathbb{F}_q^*}\sum_{i=0}^{h-1}\beta_i\prod_{\substack{c\in \mathbb{F}_q^*\\c\neq s}}\left(g_a(z)+cY \right)^{q^h} \left(g_a(z)+sY \right)^{q^i}\label{eq:poli2}\\
        &=\frac{1}{\prod_{\substack{s\in \mathbb{F}_q^*}}\left(g_a(z)+sY \right)^{q^h}}\sum_{s \in \mathbb{F}_q^*}\sum_{i=0}^{h-1}\beta_i\prod_{\substack{c\in \mathbb{F}_q^*\\c\neq s}}\left(g_a(z)^{q^h}+cY^{q^h} \right) \left(g_a(z)^{q^i}+sY^{q^i} \right)\nonumber\\
        G_{a,u_2}(Y)&=\frac{1}{\prod_{\substack{s\in \mathbb{F}_q^*}}\left(g_a(z)+sY \right)^{q^h}}\sum_{s \in \mathbb{F}_q^*}\prod_{\substack{c\in \mathbb{F}_q^*\\c\neq s}}\left(g_a(z)^{q^h}+cY^{q^h} \right)\sum_{i=0}^{h-1}\beta_i \left(g_a(z)^{q^i}+sY^{q^i} \right)\nonumber.
        \end{align}
Now, set
$$ \mathcal{N}_{a,u_2}(Y)=\sum_{s \in \mathbb{F}_q^*}\prod_{\substack{c\in \mathbb{F}_q^*\\c\neq s}}\left(g_a(z)^{q^h}+cY^{q^h} \right)\sum_{i=0}^{h-1}\beta_i \left(g_a(z)^{q^i}+sY^{q^i}\right) .$$ 
From Proposition \ref{pro:group}, we have \[\prod_{\substack{c\in \mathbb{F}_q^*\\c\neq s}}\left(g_a(z)^{q^h}+cY^{q^h} \right) =\sum_{l=0}^{q-2}(-1)^ls^{l}g_a(z)^{q^h(q-2-l)}Y^{q^hl}\] So
\begin{align*}
\mathcal{N}_{a,u_2}(Y)&=\sum_{s \in \mathbb{F}_q^*}\left( \sum_{l=0}^{q-2}(-1)^ls^{l}g_a(z)^{q^h(q-2-l)}Y^{q^hl} \right)\sum_{i=0}^{h-1}\beta_i \left(g_a(z)^{q^i}+sY^{q^i} \right)\\
&=\sum_{i=0}^{h-1}\sum_{s \in \mathbb{F}_q^*}\left( \sum_{l=0}^{q-2}(-1)^ls^{l}g_a(z)^{q^h(q-2-l)}Y^{q^hl} \right)\beta_i \left(g_a(z)^{q^i}+sY^{q^i} \right)\\
&=\sum_{i=0}^{h-1}\sum_{s \in \mathbb{F}_q^*}\sum_{l=0}^{q-2}\beta_i \left( (-1)^ls^{l}g_a(z)^{q^h(q-2-l)}Y^{q^hl} g_a(z)^{q^i}+(-1)^ls^{l}g_a(z)^{q^h(q-2-l)}Y^{q^hl}sY^{q^i} \right)\\
&=\sum_{i=0}^{h-1}\sum_{s \in \mathbb{F}_q^*}\sum_{l=0}^{q-2}\beta_i \left( (-1)^ls^{l}g_a(z)^{q^h(q-2-l)+q^i}Y^{q^hl} +(-1)^ls^{l+1}g_a(z)^{q^h(q-2-l)}Y^{q^{h}l+q^i} \right)\\
&=\sum_{i=0}^{h-1}\sum_{l=0}^{q-2}\beta_i \left( (-1)^l\sum_{s \in \mathbb{F}_q^*}s^{l}g_a(z)^{q^h(q-2-l)+q^i}Y^{q^hl} +(-1)^l\sum_{s \in \mathbb{F}_q^*}s^{l+1}g_a(z)^{q^h(q-2-l)}Y^{q^{h}l+q^i} \right)\\
&=\sum_{i=0}^{h-1}\sum_{l=0}^{q-2}\beta_i \left( (-1)^lg_a(z)^{q^h(q-2-l)+q^i}Y^{q^hl}\sum_{s \in \mathbb{F}_q^*}s^{l} +(-1)^lg_a(z)^{q^h(q-2-l)}Y^{q^{h}l+q^i}\sum_{s \in \mathbb{F}_q^*}s^{l+1} \right)\\
\mathcal{N}_{a,u_2}(Y)&=\sum_{i=0}^{h-1}\beta_i \left( \sum_{l=0}^{q-2}(-1)^lg_a(z)^{q^h(q-2-l)+q^i}Y^{q^hl}\sum_{s \in \mathbb{F}_q^*}s^{l} +\sum_{l=0}^{q-2}(-1)^lg_a(z)^{q^h(q-2-l)}Y^{q^{h}l+q^i}\sum_{s \in \mathbb{F}_q^*}s^{l+1} \right).
\end{align*}
From Proposition \ref{pro:group}, $\sum_{s \in \mathbb{F}_q^*}s^{l}=\begin{cases}
0 & \text{if } q-1\nmid l \\
-1 & \text{otherwise}
\end{cases}$.
Therefore, out of the terms of the sum, only the one with $l=0$ and $l+1=q-1$ does not cancel out. Thus
\begin{align*}
\mathcal{N}_{a,u_2}(Y)&=-\sum_{i=0}^{h-1}\beta_i \left( g_a(z)^{q^h(q-2)+q^i}+(-1)^{q-2}g_a(z)^{q^h(q-2-(q-2))}Y^{q^{h}(q-2)+q^i} \right)\\
\mathcal{N}_{a,u_2}(Y)&=-\sum_{i=0}^{h-1}\beta_i  g_a(z)^{q^h(q-2)+q^i}+(-1)^{q-1}\sum_{i=0}^{h-1}\beta_i Y^{q^{h}(q-2)+q^i}
.\end{align*}
Therefore, we have
\[ G_{a,u_2}(Y)=-\frac{1}{\prod_{\substack{s\in \mathbb{F}_q^*}}\left(g_a(z)+sY \right)^{q^h}}\left( \sum_{i=0}^{h-1}\beta_i  g_a(z)^{q^h(q-2)+q^i}-\sum_{i=0}^{h-1}\beta_i Y^{q^{h}(q-2)+q^i} \right). \]
By expanding the denominator, we have
$$G_{a,u_2}(Y)=-\frac{\left( \sum_{i=0}^{h-1}\beta_i  \left( e_{A}\left(\frac{u_2}{N}\right)+e_{A}(az) \right)^{q^h(q-2)+q^i}-\sum_{i=0}^{h-1}\beta_i Y^{q^{h}(q-2)+q^i} \right)}{\left( e_{A}\left(\frac{u_2}{N}\right)+e_{A}(az) \right)^{q^h(q-1)}-Y^{q^h(q-1)}}\label{eq:pol2}$$
\end{proof}
\begin{pro}\label{pro:spect}
    With the notation and hypothesis of Theorem \ref{thm:zeros} and Lemma \ref{lem:calculation}, we have on every fundamental-domain slice $\mathcal{F}_x$ of $\mathcal{F}$,
\[\left\|S^{(k)}_{\left(\frac{u_1}{N},\frac{u_2}{N}\right)}(z)\right\|_x=\left\|\sum_{s \in \mathbb{F}_q^*}G_{k,A}\left(t_{A}\left(\frac{u_2}{N}+s\frac{u_1}{N}z\right)\right)\right\|_x>\left\|\sum_{s \in \mathbb{F}_q^*} \sum_{\substack{a \in A\\ a\neq 0}}G_{k,A}\left(t_A\left(\frac{u_2}{N}+\left(s\frac{u_1}{N}+a\right)z \right)\right)\right\|_x.\] 
\end{pro}
\begin{proof}

To prove ${\left\|S^{(k)}_{\left(\frac{u_1}{N},\frac{u_2}{N}\right)}(z)\right|_x=\left\|\sum_{s \in \mathbb{F}_q^*}G_{k,A}\left(t_{A}\left(\frac{u_2}{N}+s\frac{u_1}{N}z\right)\right)\right\|_x}$ and
\newline
$\left\|\sum_{s \in \mathbb{F}_q^*}G_{k,A}\left(t_{A}\left(\frac{u_2}{N}+s\frac{u_1}{N}z\right)\right)\right\|_x>\left\|\sum_{s \in \mathbb{F}_q^*} \sum_{\substack{a \in A\\ a\neq 0}}G_{k,A}\left(t_A\left(\frac{u_2}{N}+\left(s\frac{u_1}{N}+a\right)z \right)\right)\right\|_x$,  since our norm is ultrametric we just have to explicitly compute $\sum_{s \in \mathbb{F}_q^*}G_{k,A}\left(t_{A}\left(\frac{u_2}{N}+s\frac{u_1}{N}z\right)\right)$ and show the inequality \newline$\left\|\sum_{s \in \mathbb{F}_q^*}G_{k,A}\left(t_{A}\left(\frac{u_2}{N}+s\frac{u_1}{N}z\right)\right)\right\|_x>\sup_{a\in A\setminus \left\{ 0\right\}}\left\|\sum_{s \in \mathbb{F}_q^*}G_{k,A}\left(t_{A}\left(\frac{u_2}{N}+s\frac{u_1}{N}z+az \right)\right)\right\|_x$ for all $x\geq0$.
\allowdisplaybreaks

Recall that we set:
\begin{equation}
     G_{a,u_2}\left(e_A\left( \frac{u_1}{N}z \right)\right)=\sum_{s \in \mathbb{F}_q^*}G_{k,A}\left(t_{A}\left(\frac{u_2}{N}+s\frac{u_1}{N}z+az \right)\right)\label{eq:Gka}.
\end{equation}
From  Proposition \ref{pro:log_A1}, $\beta_i$ coefficients of $\log_A$ verify $\beta_i=(-1)^i\frac{\tilde\pi^{q^i-1}}{L_i} $ and $\nu_\infty(\beta_i)=0$.

The calculation from Lemma \ref{lem:calculation} shows us that $G_{a,u_2}(Y)$ can be written as a rational function of $Y$.
We now compare the spectral norm of $G_{a,u_2}(e_A\left( \frac{u_1}{N}z \right))$ and $G_{0,u_2}(e_A\left( \frac{u_1}{N}z \right))$ for $a\neq 0$, this comparison will show that $G_{0,u_2}(e_A\left( \frac{u_1}{N}z \right))$ will be the unique dominant part in terms of spectral norm of the expression $S^{(k)}_{\left( \frac{u_1}{N},\frac{u_2}{N} \right)}(z)=\sum_{a\in A} G_{a,u_2}\left(e_A\left( \frac{u_1}{N}z \right)\right)$.

Now, let us analyse the norm of $G_{a,u_2}(e\left(\frac{u_1}{N}\right))$. We have
$$G_{a,u_2}\left(e_{A}\left(\frac{u_1}{N}z\right)\right)=-\frac{\left( \sum_{i=0}^{h-1}\beta_i  \left( e_{A}\left(\frac{u_2}{N}\right)+e_{A}(az) \right)^{q^h(q-2)+q^i}-\sum_{i=0}^{h-1}\beta_i \left(e_{A}\left(\frac{u_1}{N}z\right)\right)^{q^{h}(q-2)+q^i} \right)}{\left( e_{A}\left(\frac{u_2}{N}\right)+e_{A}(az) \right)^{q^h(q-1)}-\left(e_{A}\left(\frac{u_1}{N}z\right)\right)^{q^h(q-1)}}.$$
Since we only consider the element of $\mathcal{F}$, for the proof of this proposition, we have $|z|=|z|_i$.

For $G_{a,u_2}$, where $a\neq0$, there are two distinct case : $|z|>1$ and $|z|=1$. 

First, for the case $|z|>1$, we have  $|e_{A}(az)|>1$. Since  $|u_1|,|u_2|<|N|$, we get from  Proposition \ref{pro:e_inequalities} and Lemma \ref{lem:log_valuation} that $\left|e_{A}\left(\frac{u_1}{N}z\right)\right|,\left|e_{A}\left(\frac{u_2}{N}\right)\right|<|e_{A}(az)|$. So \[\left|\left( e_{A}\left(\frac{u_2}{N}\right)+e_{A}(az) \right)^{q^h(q-1)}-e_{A}\left(\frac{u_1}{N}z\right)^{q^h(q-1)}\right|=\left|e_{A}(az)^{q^h(q-1)}\right|.\] Furthermore, since $|\beta_i|=1$, using the inequalities $\left|e_{A}\left(\frac{u_1}{N}z\right)\right|,\left|e_{A}\left(\frac{u_2}{N}\right)\right|<|e_{A}(az)|$, we get 
 \[\left| \sum_{i=0}^{h-1}\beta_i  \left( e_{A}\left(\frac{u_2}{N}\right)+e_{A}(az) \right)^{q^h(q-2)+q^i}-\sum_{i=0}^{h-1}\beta_i e_{A}\left(\frac{u_1}{N}z\right)^{q^{h}(q-2)+q^i}\right|=\left|\beta_{h-1}e_{A}(az)^{q^h(q-2)+q^{h-1}}\right|.\] Hence, 
\begin{equation}
\text{for $a\neq 0$ }\text{ and }|z|> 1, \text{ we have } \left|G_{a,u_2}\left(e_{A}\left(\frac{u_1}{N}z\right)\right)\right|=\left|\beta_{h-1}e_{A}(az)^{-q^h+q^{h-1}}\right|\label{eq:Ba }.
\end{equation}

For the case where $|z|=1$, we still have $\left|e_{A}\left(\frac{u_1}{N}z\right)\right|,\left|e_{A}\left(\frac{u_2}{N}\right)\right|<1\leq|e_{A}(az)|$. So
{\small\[\left| \sum_{i=0}^{h-1}\beta_i  \left( e_{A}\left(\frac{u_2}{N}\right)+e_{A}(az) \right)^{q^h(q-2)+q^i}-\sum_{i=0}^{h-1}\beta_i e_{A}\left(\frac{u_1}{N}z\right)^{q^{h}(q-2)+q^i}\right|\leq\max\left(\left|\beta_{h-1}e_{A}(az)^{q^h(q-2)+q^{h-1}}\right|,1\right)\]}
and we still have  $\left|\left( e_{A}\left(\frac{u_2}{N}\right)+e_{A}(az) \right)^{q^h(q-1)}-e_{A}\left(\frac{u_1}{N}z\right)^{q^h(q-1)}\right|=\left|e_{A}(az)^{q^h(q-1)}\right|$. Hence, for $a\neq 0$  and $|z|= 1$, we have \begin{equation}
\left|G_{a,u_2}\left(e_{A}\left(\frac{u_1}{N}z\right)\right)\right|\leq\max\left(\left|\beta_{h-1}e_{A}(az)^{-q^h+q^{h-1}}\right|,\frac{1}{\left|e_{A}(az)^{q^h(q-1)}\right|}\right)\leq1\label{eq:Ba2}.    
\end{equation}

In particular if $|a|>1$ we can easily derive that 
\begin{align}
    \left|G_{a,u_2}\left(e_{A}\left(\frac{u_1}{N}z\right)\right)\right|&=\left|\beta_{h-1}e_{A}(az)^{-q^h+q^{h-1}}\right|\label{eq:ba3}
\end{align}

Now, for $G_{0,u_2}$ (i.e.,$G_{a,u_2}$ where $a=0$), we have :
\begin{equation}    
G_{0,u_2}\left(e_{A}\left(\frac{u_1}{N}z\right)\right)=-\frac{\left( \sum_{i=0}^{h-1}\beta_i  \left( e_{A}\left(\frac{u_2}{N}\right) \right)^{q^h(q-2)+q^i}-\sum_{i=0}^{h-1}\beta_i e_{A}\left(\frac{u_1}{N}z\right)^{q^{h}(q-2)+q^i} \right)}{\left( e_{A}\left(\frac{u_2}{N}\right)\right)^{q^h(q-1)}-e_{A}\left(\frac{u_1}{N}z\right)^{q^h(q-1)}}.\label{eq:G0equation}
\end{equation}
If $\left|\frac{u_1}{N}z\right|> \left|\frac{u_2}{N}\right|$, we have $\left|e_{A}\left(\frac{u_1}{N}z\right)\right|>\left|e_{A}\left(\frac{u_2}{N}\right)\right|$. Hence $| e_{A}\left(\frac{u_1}{N}z\right)|^{q^h(q-1)}>|e_A\left(\frac{u_2}{N}\right)|^{q^h(q-1)}$. Thus 
\begin{equation}
    \left|\left( e_{A}\left(\frac{u_2}{N}\right)\right)^{q^h(q-1)}-e_{A}\left(\frac{u_1}{N}z\right)^{q^h(q-1)}\right|=\left| e_{A}\left(\frac{u_1}{N}z\right) \right|^{q^h(q-1)}.\label{eq:denominator_u1>u2}
\end{equation}
Furthermore,
\begin{equation}
 \left|\beta_i  \left( e_{A}\left(\frac{u_1}{N}z\right) \right)^{q^h(q-2)+q^i}\right|>\left|\beta_i  \left( e_{A}\left(\frac{u_2}{N}\right) \right)^{q^h(q-2)+q^i}\right|.\label{eq:inequality_u1>u2}  
\end{equation} 
In the case where $\left|\frac{u_1}{N}z\right|> \left|\frac{u_2}{N}\right|$ and $\left|e_A\left(\frac{u_1}{N}z\right)\right|>1$,  
by inequality \eqref{eq:inequality_u1>u2} we have
\[ \left|\sum_{i=0}^{h-1}\beta_i  \left( e_{A}\left(\frac{u_2}{N}\right) \right)^{q^h(q-2)+q^i}-\sum_{i=0}^{h-1}\beta_i e_{A}\left(\frac{u_1}{N}z\right)^{q^{h}(q-2)+q^i}\right|=\left|\beta_{h-1} e_{A}\left(\frac{u_1}{N}z\right)^{q^{h}(q-2)+q^{h-1}}\right|.\]
Therefore, by equality \eqref{eq:G0equation} and \eqref{eq:denominator_u1>u2}  $|G_{0,u_2}|=|\beta_{h-1}|\left| e_{A}\left(\frac{u_1}{N}z\right)^{-q^{h}+q^{h-1}}\right|$. Furthermore, since in this case $\left|\frac{u_1}{N}z\right|>1$, we have $|z|_i>|\frac{N}{u_1}|>1$ and by equality \eqref{eq:Ba } $: \left|G_{a,u_2}\left(e_{A}\left(\frac{u_1}{N}z\right)\right)\right|=\left|\beta_{h-1}e_{A}(az)^{-q^h+q^{h-1}}\right|$. Also, since $|a|>|\frac{u_1}{N}|$, from Proposition \ref{pro:e_inequalities} we have $|e_A(az)|>|e_A\left(\frac{u_1}{N}z\right)|$. Hence
\[ {\left|G_{0,u_2}\left(e_A\left( \frac{u_1}{N}z\right)\right)\right|=\left|\beta_{h-1}\right|\left| e_{A}\left(\frac{u_1}{N}z\right)^{-q^{h}+q^{h-1}}\right|}>{\left|\beta_{h-1}\right|\left|e_{A}(az)^{-q^h+q^{h-1}}\right|}={\left|G_{a,u_2}\left(e_A\left( \frac{u_1}{N}z\right)\right)\right|}. \]

Furthermore, since these values are constant on $\mathcal{F}_x$, it follows that 
$${\left\|G_{0,u_2}\left(e_A\left( \frac{u_1}{N}z\right)\right)\right\|_x}>{\left\|G_{a,u_2}\left(e_A\left( \frac{u_1}{N}z\right)\right)\right\|_x}\text{ for $a\neq 0$ and for $\left|\frac{u_1}{N}z\right|> \left|\frac{u_2}{N}\right|$ and $\left|e_A\left(\frac{u_1}{N}z\right)\right|>1$ }.$$
In the case where $\left|\frac{u_1}{N}z\right|> \left|\frac{u_2}{N}\right|$ and $\left|e_A\left(\frac{u_1}{N}z\right)\right|<1$, 
by inequality \eqref{eq:inequality_u1>u2}, we get 
\[\left| \sum_{i=0}^{h-1}\beta_i  \left( e_{A}\left(\frac{u_2}{N}\right) \right)^{q^h(q-2)+q^i}-\sum_{i=0}^{h-1}\beta_i e_{A}\left(\frac{u_1}{N}z\right)^{q^{h}(q-2)+q^i}\right|=\left|\beta_0 e_{A}\left(\frac{u_1}{N}z\right)^{q^{h}(q-2)+1}\right|.\]
By equality \eqref{eq:G0equation} and \eqref{eq:denominator_u1>u2}, it follows that $|G_{0,u_2}|=\left|\beta_0 e_{A}\left(\frac{u_1}{N}z\right)^{-q^{h}+1}\right|$. Since in that case $\left|\frac{u_1}{N}z\right|<1$, we have $\left|\beta_0 e_{A}\left(\frac{u_1}{N}z\right)^{-q^{h}+1}\right|>1$.
From equation \eqref{eq:Ba2} and  equation \eqref{eq:Ba } cases we have $1\geq{\left|G_{a,u_2}\left(e_{A}\left(\frac{u_1}{N}z\right)\right)\right|}$. 
Consequently, just as in the previous cases 
$${\left\|G_{0,u_2}\left(e_A\left( \frac{u_1}{N}z\right)\right)\right\|_x}>{\left\|G_{a,u_2}\left(e_A\left( \frac{u_1}{N}z\right)\right)\right\|_x}\text{ for $a\neq 0$ and for $\left|\frac{u_1}{N}z\right|> \left|\frac{u_2}{N}\right|$ and $\left|e_A\left(\frac{u_1}{N}z\right)\right|<1$ }$$
In the case where $\left|\frac{u_1}{N}z\right|> \left|\frac{u_2}{N}\right|$ and $\left|e_A\left(\frac{u_1}{N}z\right)\right|=1$, set $z_1=\alpha\frac{N}{u_1}$ and $\alpha \in \bar{\mathbb{F}}_q$ such that its minimal polynomial is of degree greater than $q^{h+1}(q-2)+q^{h}$. Recall that $\beta_i=(-1)^i L_i^{-1}\tilde \pi^{q^i-1}$ and $\left|\beta_i\right|=1$. From Proposition \ref{pro:eA0} the $q^i$-th coefficient of $e_A$ is $\tilde\pi^{q^i-1} D_i^{-1}$ and for   $i\in\left\{0,1\right\}$ , $|\tilde\pi^{q^i-1} D_i^{-1}|=1$ and for $i\geq2$ $|\tilde\pi^{q^i-1} D_i^{-1}|<1$, we have  $e_{A}(z_1\frac{u_1}{N})=e_A(\alpha)=\alpha+\frac{\tilde\pi^{q-1}}{T^q-T}\alpha^{q}+o(\alpha)$ and we get $$\sum_{i=0}^{h-1}\beta_i e_{A}\left(\frac{u_1}{N}z_1\right)^{q^{h}(q-2)+q^i}=\sum_{i=0}^{h-1}\beta_i\left(\left(\alpha\right)+\frac{\tilde\pi^{q-1}}{T^q-T}\alpha^{q}\right)^{q^{h}(q-2)+q^i}+o(\alpha).$$
Furthermore, since $\tilde\pi^{q-1}$ and in particular $\tilde\pi^{q^i-1}$ is $K_\infty$-rational ( Proposition \ref{pro:pi}), the only non $K_\infty$ rational element in the expression of $G_{0,u_2}$ is $\alpha$ and by expanding the power of $q^h(q-2)+q^i$, we get 
$$G_{0,u_2}=\sum_{i=0}^{h-1}\sum_{j=0}^{q^h(q-2)+q^i}\beta_i\binom{q^h(q-2)+q^i}{j}\left(\left(\alpha\right)^j\left(\frac{\tilde\pi^{q-1}}{T^q-T}\alpha^{q}\right)^{q^h(q-2)+q^i-j}\right)+o(\alpha),$$
if we set \[G_{0,u_2}'=\sum_{i=0}^{h-1}\sum_{j=0}^{q^h(q-2)+q^i}\beta_i\binom{q^h(q-2)+q^i}{j}\left(\frac{\tilde\pi^{q-1}}{T^q-T}\right)^{{q^h(q-2)+q^i-j}}\left(\alpha^{{q^{h+1}(q-2)+q^{i+1}+(1-q)j}}\right)\]
we have \[G_{0,u_2}'=G_{0,u_2}''+{\beta_{h-1}}\left(\frac{\tilde\pi^{q-1}}{T^q-T}\right)^{q^{h}(q-2)+q^{h-1}}\left(\alpha^{q^{h+1}(q-2)+q^{h}}\right)\] where $G_{0,u_2}''$ has no power of $\alpha$ greater or equal to $q^{h+1}(q-2)+q^h$
so $G_{0,u_2}'$ is of the form \[G_{0,u_2}'=\sum_{j=0}^{q^{h+1}(q-2)+q^h}\beta_j'\alpha^{j}\] where 
\[\left|\beta'_{q^{h+1}(q-2)+q^h}\right|=\left|{\beta_{h-1}}\left(\frac{\tilde\pi^{q-1}}{T^q-T}\right)^{q^{h}(q-2)+q^{h-1}}\right|=1.\]  
Therefore, by Theorem \ref{thm : norm1}, $|G_{0,u_2}'|\geq1$. Since $1>|o(1)|$, it follows that we have $|G_{0,u_2}|\geq1$,
thus that value is attained or exceeded by an element of the region, then we must have
$\left\|G_{0,u_2}\left(e_A\left( \frac{u_1}{N}z\right)\right)\right\|_x\ge1$. Since in this case $|z|=|\frac{N}{u_1}|>1$, otherwise $\left|e_A\left(\frac{u_1}{N}z\right)\right|\neq 1$ (Proposition \ref{pro:preimage}), from equality \eqref{eq:Ba }, we get  $\left|G_{a,u_2}\left(e_A\left( \frac{u_1}{N}z\right)\right)\right|=\left|\beta_{h-1}e_{A}(az)^{-q^h+q^{h-1}}\right|<1$ for $a\neq 0$. Furthermore, since $\left|\beta_{h-1}e_{A}(az)^{-q^h+q^{h-1}}\right|$ is constant for $|z|$ constant, we get \[\left\|G_{a,u_2}\left(e_A\left( \frac{u_1}{N}z\right)\right)\right\|_x=\left\|\beta_{h-1}e_{A}(az)^{-q^h+q^{h-1}}\right\|_x<1.\] Thus
$${\left\|G_{0,u_2}\left(e_A\left( \frac{u_1}{N}z\right)\right)\right\|_x}>{\left\|G_{a,u_2}\left(e_A\left( \frac{u_1}{N}z\right)\right)\right\|_x}\text{ for $a\neq 0$ and for $\left|\frac{u_1}{N}z\right|> \left|\frac{u_2}{N}\right|$ and $\left|e_A\left(\frac{u_1}{N}z\right)\right|=1$ }.$$
Now if $\left|\frac{u_1}{N}z\right|<\left|\frac{u_2}{N}\right|$, 
we have $\left|e_A\left(\frac{u_1}{N}z\right)\right|<\left|e_A\left(\frac{u_2}{N}\right)\right|$. Thus,
\begin{equation}
    \left|\left( e_{A}\left(\frac{u_2}{N}\right)\right)^{q^h(q-1)}-e_{A}\left(\frac{u_1}{N}z\right)^{q^h(q-1)}\right|=\left| e_{A}\left(\frac{u_2}{N}\right) \right|^{q^h(q-1)}.\label{eq:denominator_u1<u2}
\end{equation}

Since $\left|\beta_i  \left( e_{A}\left(\frac{u_2}{N}\right) \right)^{q^h(q-2)+q^i}\right|<\left|\beta_0  \left( e_{A}\left(\frac{u_2}{N}\right) \right)^{q^h(q-2)+1}\right|$ for $i>0$, we have :
\[\left| \sum_{i=0}^{h-1}\beta_i  \left( e_{A}\left(\frac{u_2}{N}\right) \right)^{q^h(q-2)+q^i}-\sum_{i=0}^{h-1}\beta_i e_{A}\left(\frac{u_1}{N}z\right)^{q^{h}(q-2)+q^i}\right|=\left|\beta_0 e_{A}\left(\frac{u_2}{N}\right)^{q^{h}(q-2)+1}\right|.\]
Furthermore, by equality \eqref{eq:G0equation} and \eqref{eq:denominator_u1<u2}, $|G_{0,u_2}|=|\beta_0 e_{A}\left(\frac{u_2}{N}\right)^{-q^{h}+1}|>1$. In addition, since $1\geq{\left|G_{a,u_2}\left(e_A\left( \frac{u_1}{N}z\right)\right)\right|}$ (\eqref{eq:Ba } and \eqref{eq:Ba2}), we get ${\left|G_{0,u_2}\left(e_A\left( \frac{u_1}{N}z\right)\right)\right|}>{\left|G_{a,u_2}\left(e_A\left( \frac{u_1}{N}z\right)\right)\right|}$.
As these values are constant on $\mathcal{F}_x$, we get
$${\left\|G_{0,u_2}\left(e_A\left( \frac{u_1}{N}z\right)\right)\right\|_x}>{\left\|G_{a,u_2}\left(e_A\left( \frac{u_1}{N}z\right)\right)\right\|_x}\text{ for $a\neq 0$ and for $\left|\frac{u_1}{N}z\right|< \left|\frac{u_2}{N}\right|$ }$$
Now, if $\left|\frac{u_1}{N}z\right|= \left|\frac{u_2}{N}\right|$, since $1> \left|\frac{u_2}{N}\right|$, we obviously have 
$$\left|G_{0,u_2}\left(e_{A}\left(\frac{u_1}{N}z\right)\right)\right|\geq \frac{\left| \sum_{i=0}^{h-1}\beta_i  \left( e_{A}\left(\frac{u_2}{N}\right) \right)^{q^h(q-2)+q^i}-\sum_{i=0}^{h-1}\beta_i e_{A}\left(\frac{u_1}{N}z\right)^{q^{h}(q-2)+q^i}\right|}{\max\left( \left|e_{A}\left(\frac{u_2}{N}\right)\right|,\left|e_{A}\left(\frac{u_1}{N}z\right)\right|\right)^{q^h(q-1)}}.$$
So, the denominator is constant since $|z|$ is constant, now for the numerator, since $1> \left|\frac{u_2}{N}\right|=\left|\frac{u_1}{N}z\right|$, for $i<j$, we have \[\left|\beta_i  \left( e_{A}\left(\frac{u_1}{N}z\right) \right)^{q^h(q-2)+q^i}\right|>\left|\beta_j  \left( e_{A}\left(\frac{u_1}{N}z\right) \right)^{q^h(q-2)+q^j}\right|\] and \[\left|\beta_i  \left( e_{A}\left(\frac{u_2}{N}\right) \right)^{q^h(q-2)+q^i}\right|>\left|\beta j  \left( e_{A}\left(\frac{u_2}{N}\right) \right)^{q^h(q-2)+q^j}\right|.\] So, to prove the spectral norm inequality, we just have to construct a $z_1$ such that
{\small\begin{align*}\left| \left( e_{A}\left(\frac{u_2}{N}\right) \right)^{q^h(q-2)+1}-\left( e_{A}\left(\frac{u_1}{N}z_1\right) \right)^{q^h(q-2)+1}\right|=\left|  \left( e_{A}\left(\frac{u_2}{N}\right) \right)^{q^h(q-2)+1}\right|=\left|\left( e_{A}\left(\frac{u_1}{N}z_1\right) \right)^{q^h(q-2)+1}\right|.    \end{align*}} 
Since in this case $\left|\frac{u_1}{N}z\right|=\left|\frac{u_2}{N}\right|$, we have $|z|=\left|\frac{u_2}{u_1}\right|$.
Now, let us take $\alpha \in \bar{\mathbb{F}}_q$ such that the minimal polynomial of $\alpha$ is of degree greater than $q^h(q-2)+1$ and set $z_1=\alpha\frac{u_2}{u1}$. 
\allowdisplaybreaks
Since $e_A(z)$, as a power series, is of the form $z+\sum_{i\geq1}\frac{\tilde\pi^{q^i-1}}{D_i}z^{q^i}$, where $\left|\frac{\tilde\pi^{q^i-1}}{D_i}\right|\leq1$; 
for $|z|<1$, we have $e_A(z)=z+o(z)$, so
\begin{align*}  
&\mathrel{\phantom{=}} \left( e_{A}\left(\frac{u_2}{N}\right) \right)^{q^h(q-2)+1}-\left( e_A\left(\frac{u_1}{N}z_1\right) \right)^{q^h(q-2)+1} \\
&=\left(\frac{u_2}{N}\right)^{q^h(q-2)+1}-\left(\frac{u_1}{N}z_1\right)^{q^h(q-2)+1}+o\left(\frac{u_2}{N}\right)^{q^h(q-2)+1} -o\left(\frac{u_1}{N}z_1\right)^{q^h(q-2)+1}\\
&=\left(\frac{u_2}{N}\right)^{q^h(q-2)+1}-\alpha^{q^h(q-2)+1}\left(\frac{u_2}{N}\right)^{q^h(q-2)+1} +o\left(\frac{u_2}{N}\right)^{q^h(q-2)+1}
\end{align*}
\[ \left( e_{A}\left(\frac{u_2}{N}\right) \right)^{q^h(q-2)+1}-\left( e_A\left(\frac{u_1}{N}z_1\right) \right)^{q^h(q-2)+1} = (1-\alpha^{q^h(q-2)+1})\left(\frac{u_2}{N}\right)^{q^h(q-2)+1} +o\left(\frac{u_2}{N}\right)^{q^h(q-2)+1},\]
where $|1-\alpha^{q^h(q-2)+1}|=1$, as the degree of the minimal polynomial of $\alpha$ is greater than $q^h(q-2)+1$.
Hence, \begin{align*}\left|\left( e_{A}\left(\frac{u_2}{N}\right) \right)^{q^h(q-2)+1}-\left( e_A\left(\frac{u_1}{N}z_1\right) \right)^{q^h(q-2)+1}
\right|&=\left|(1-\alpha^{q^h(q-2)+1})\left(\frac{u_2}{N}\right)^{q^h(q-2)+1}\right|\\&=\left|\left(\frac{u_2}{N}\right)^{q^h(q-2)+1}\right|.\end{align*}
Futhermore, since $1> \left|\frac{u_2}{N}\right|$, we have \[\left|\left(\frac{u_2}{N}\right)^{q^h(q-2)+1}\right|=\left|\left( e_{A}\left(\frac{u_2}{N}\right) \right)^{q^h(q-2)+1}\right|<1.\]
Therefore \[\left|\left( e_{A}\left(\frac{u_2}{N}\right) \right)^{q^h(q-2)+1}-\left( e_A\left(\frac{u_1}{N}z_1\right) \right)^{q^h(q-2)+1}
\right|=\left|\left( e_{A}\left(\frac{u_2}{N}\right) \right)^{q^h(q-2)+1}\right|>\left|\left( e_{A}\left(\frac{u_2}{N}\right) \right)^{q^h(q-1)}\right|.\]
So \[\left\|G_{0,u_2}\left(e_A\left( \frac{u_1}{N}z\right)\right)\right\|_x\geq\frac{1}{\left|\beta_0\right|}\left|\left( e_{A}\left(\frac{u_2}{N}\right) \right)^{-q^h+1}\right|>1\] and since $1\geq{\left|G_{a,u_2}\left(e_A\left( \frac{u_1}{N}z\right)\right)\right|}$ (equation \eqref{eq:Ba } and \eqref{eq:Ba2}),
we have \[{\left\|G_{0,u_2}\left(e_A\left( \frac{u_1}{N}z\right)\right)\right\|_x}>1\geq{\left|G_{a,u_2}\left(e_A\left( \frac{u_1}{N}z\right)\right)\right|}.\]
Hence the inequality
$${\left\|G_{0,u_2}\left(e_A\left( \frac{u_1}{N}z\right)\right)\right\|_x}>{\left\|G_{a,u_2}\left(e_A\left( \frac{u_1}{N}z\right)\right)\right\|_x}\text{ for $a\neq 0$ and for $\left|\frac{u_1}{N}z\right|= \left|\frac{u_2}{N}\right|$ }$$
Therefore, in all cases, we have $\left\|G_{0,u_2}\left(e_{A}\left(\frac{u_1}{N}z\right)\right)\right\|_x>\left\|G_{a,u_2}\left(e_{A}\left(\frac{u_1}{N}z\right)\right)\right\|_x$ for $a \neq 0$. From  equation \eqref{eq:ba3} we know that for $|a|>1$, $\left\|G_{a,u_2}\right\|$ is constant on $\mathcal{F}_x$ and decrease as $|a|$ increase. Hence, $\sup_{a\in A \setminus \left\{0\right\}}\left\|G_{a,u_2}\left(e_A\left( \frac{u_1}{N}z\right)\right)\right\|_x$ is attained by an element of $A\setminus\left\{0\right\}$. \newline Thus $\left\|G_{0,u_2}\left(e_A\left( \frac{u_1}{N}z\right)\right)\right\|_x>\sup_{a\in A \setminus \left\{0\right\}}\left\|G_{a,u_2}\left(e_A\left( \frac{u_1}{N}z\right)\right)\right\|_x$ and it follows that
\[ \left\|\sum_{s \in \mathbb{F}_q^*}G_{k,A}\left(t_{A}\left(\frac{u_2}{N}+s\frac{u_1}{N}z\right)\right)\right\|_x>\sup_{a\in A\setminus\left\{0\right\}}\left\|\sum_{s \in \mathbb{F}_q^*}G_{k,A}\left(t_{A}\left(\frac{u_2}{N}+s\frac{u_1}{N}z+az \right)\right)\right\|_x .\]
For $a\neq 0$ and by the ultrametric property of the norm, we have $$\left\|\sum_{s \in \mathbb{F}_q^*}G_{k,A}\left(t_{A}\left(\frac{u_2}{N}+s\frac{u_1}{N}z\right)\right)\right\|_x >\left\|\sum_{s \in \mathbb{F}_q^*} \sum_{\substack{a \in A\\ a\neq 0}}G_k\left(t_A\left(\frac{u_2}{N}+\left(s\frac{u_1}{N}+a\right)z \right)\right)\right\|_x$$ and $$\left\|S^{(k)}_{\left(\frac{u_1}{N},\frac{u_2}{N}\right)}(z)\right\|_x=\left\|\sum_{s \in \mathbb{F}_q^*}G_{k,A}\left(t_{A}\left(\frac{u_2}{N}+s\frac{u_1}{N}z\right)\right)\right\|_x.$$ This proves \[\left\|S^{(k)}_{\left(\frac{u_1}{N},\frac{u_2}{N}\right)}(z)\right\|_x=\left\|\sum_{s \in \mathbb{F}_q^*}G_{k,A}\left(t_{A}\left(\frac{u_2}{N}+s\frac{u_1}{N}z\right)\right)\right\|_x>\left\|\sum_{s \in \mathbb{F}_q^*} \sum_{\substack{a \in A\\ a\neq 0}}G_k\left(t_A\left(\frac{u_2}{N}+\left(s\frac{u_1}{N}+a\right)z \right)\right)\right\|_x \]
on every $\mathcal{F}_x$ for $x\geq 0$.
\end{proof}

\begin{proof}[\textbf{Proof of Theorem} \ref{thm:zeros}]
For the zero locations, since
\[ \left\|S^{(k)}_{\left(\frac{u_1}{N},\frac{u_2}{N}\right)}(z)\right\|_x=\left\|\sum_{s \in \mathbb{F}_q^*}G_{k,A}\left(t_{A}\left(\frac{u_2}{N}+s\frac{u_1}{N}z\right)\right)\right\|_x>\left\|\sum_{s \in \mathbb{F}_q^*} \sum_{\substack{a \in A\\ a\neq 0}}G_k\left(t_A\left(\frac{u_2}{N}+\left(s\frac{u_1}{N}+a\right)z \right)\right)\right\|_x \]
on every $\mathcal{F}_x$ for $x\geq 0$
(Proposition \ref{pro:spect}), and by Lemma \ref{lem:zeros}, $S^{(k)}_{\left(\frac{u_1}{N},\frac{u_2}{N}\right)}(z)$  has the same number of zeros as $\sum_{s \in \mathbb{F}_q^*}G_{k,A}\left(t_{A}\left(\frac{u_2}{N}+s\frac{u_1}{N}z\right)\right)$ on $\mathcal{F}_x$ for all $x\geq 0$.
From  equation \eqref{eq:Gka} and Proposition \ref{pro:preimage}, finding the zeros of
\[ \sum_{s \in \mathbb{F}_q^*}G_{k,A}\left(t_{A}\left(\frac{u_2}{N}+s\frac{u_1}{N}z\right)\right) \] on the fundamental domain is equivalent to finding the zero of $G_{0,u_2}(Y)$ and its numerator
$$\mathcal{N}_{0,u_2}(Y)=\sum_{i=0}^{h-1}\beta_i  e_{A}\left(\frac{u_2}{N}\right)^{q^h(q-2)+q^i}-\sum_{i=0}^{h-1}\beta_i Y^{q^{h}(q-2)+q^i}$$
(minus the zeros of the denominator that are shared with the numerator).
To do so, we have to analyse its Newton polygon.
 
The n-th coefficient of $\mathcal{N}_{a,u_2}(Y)$ is of the form :

if $n=0$,the n-th coefficient is \[\sum_{i=0}^{h-1}\beta_i  e_{A}\left(\frac{u_2}{N}\right)^{q^h(q-2)+q^i}=e_{A}\left(\frac{u_2}{N}\right)^{q^h(q-2)}\sum_{i=0}^{h-1}\beta_i  e_{A}\left(\frac{u_2}{N}\right)^{q^i}\] that we denote by $c$,

if $n=q^{h}(q-2)+q^i$, the n-th coefficient is $\beta_i$, we also denote $E_i=q^{h}(q-2)+q^i$. So the slopes are now :

for the first slope $m_0=\frac{\nu_\infty(\beta_0)-\nu_\infty(c)}{E_0-0}$,
we have \[\nu_\infty(c) =\nu_\infty\left(e_{A}\left(\frac{u_2}{N}\right)^{q^h(q-2)}\right)+\nu_\infty\left(\sum_{i=0}^{h-1}\beta_i  e_{A}\left(\frac{u_2}{N}\right)^{q^i}\right).\] Since $\deg(u_2)<\deg(N)$, we get \[\nu_\infty\left(\sum_{i=0}^{h-1}\beta_i  e_{A}\left(\frac{u_2}{N}\right)^{q^i}\right)=\nu_\infty\left(e_{A}\left(\frac{u_2}{N}\right)\right).\] ($\nu_\infty\left(e_{A}\left(\frac{u_2}{N}\right)\right)\neq\infty$ as we assumed that $u_2\neq 0$).
Therefore, \[\nu_\infty(c) ={q^h(q-2)}\nu_\infty\left( e_{A}\left(\frac{u_2}{N}\right) \right)+\nu_\infty\left( e_{A}\left(\frac{u_2}{N}\right) \right)=(q^{h}(q-2)+1)\nu_\infty\left(e_{A}\left(\frac{u_2}{N}\right)\right).\] We also have  $E_0=(q^{h}(q-2)+1)$.
Hence, $$m_0=-\nu_\infty\left(e_{A}\left(\frac{u_2}{N}\right)\right).$$
For the other slope, since $\nu_\infty(\beta_i)=0$ for all $i$, we have :
$$m=\frac{\nu_\infty\left(\beta_{i+1}\right)-\nu_\infty\left( \beta_{i} \right)}{E_{i+1}-E_{i}}=0, $$ 
(all the valuations except the first one lie on a straight line)
Therefore, the convex hull exists only if $m_0\leq m$ which is equivalent to $-\nu_\infty\left(e_A\left(\frac{u_2}{N}\right)\right)\leq 0$.
So we have, by Newton's polygon Theorem \ref{pro:polygon}, if $y$ is a root of $\mathcal{N}_{0,u_2}(Y)$ then
$$\nu_\infty(y)=-m_0=\nu_\infty\left(e_A\left(\frac{u_2}{N}\right)\right) \text{   or  } \nu_\infty(y)=0.$$
Furthermore, since $\deg(u_2)<\deg(N)$, we have $\nu_\infty\left(e_A\left(\frac{u_2}{N}\right)\right)=\delta-d_2$ where $d_2=\deg(u_2)$ and $\delta=\deg(N)$.
So, we have $$|y|=q^{d_2-\delta} \quad\text{or}\quad |y|=1.$$
For $z\in \mathcal{F}_x$(i.e., $|z|=|z|_i=x$), with $d_1=\deg(u_1)$, from Lemma \ref{lem:log_valuation}, we have :
\[ \log_q|y|=\log_q\left|e_A\left(\frac{u_1}{N}z\right)\right| = \begin{cases}
d_1+x-\delta, & \text{if } x<\delta-d_1,\\
\displaystyle q\frac{q^{x+d_1-\delta}-1}{q-1},
& \text{if } x\geq \delta-d_1.
\end{cases}\]
We now equate these equations with the possible values of $\log_q|y|$.

First case : if  $|y|=q^{d_2-\delta}$, since $d_2-\delta< 0$, $\log_q|y|< 0$. So, we cannot have $\log_q|y|=q\frac{q^{x+d_1-\delta}-1}{q-1}<0$ because in that case we would have $x-\delta+d_1< 0$ and $x\ge \delta - d_1$, therefore, we have $\log_q|y|=d_1+x-\delta$. Hence, we have $d_2-\delta=d_1+x-\delta$. Thus 
$$x=d_2-d_1$$
Since $x\geq0$ that case is only valid for $d_2\geq d_1 $.

Now, for the case $|y|=1$, Since $\log_q|y|=0$, we have 
$$0=q\frac{q^{x+d_1-\delta}-1}{q-1}.$$
Thus
 $$x=\delta-d_1$$ 
Therefore, for the region $\mathcal{F}_x$ which has zero associated with the slope $d_2-\delta$, we have $x=d_2-d_1$ if $d_2\geq d_1$ and $x=\delta-d_1$ for the zero slope and no other zero in the fundamental domain.

For the number of zeros, for the associated $d_2-\delta$ and $0$ slope of the zeros  we just have to use Newton's polygon Theorem \ref{pro:polygon}.

Applying the theorem to $\mathcal{N}_{0,u_2}(Y)$, we get the number of zeros associated with the slope $d_2-\delta$ is $E_0=q^h(q-2)+1$. From   equation \eqref{eq:pol1}, we have $G_{0,u_2}(Y)$ has $q-1$ pole with multiplicities $q^h-1$ each but from  equation \eqref{eq:poli2},  we get that $G_{0,u_2}=\frac{1}{\prod_{\substack{s\in \mathbb{F}_q^*}}\left(g_0(z)+sY \right)^{q^h}}\mathcal{N}_{0,u_2}(Y)$. The denominator of the fraction part has $q^h$ multiplicity of pole for each $q-1$ distinct pole. Hence, $\mathcal{N}_{0,u_2}$ has exactly $(q-1)q^h-(q-1)(q^h-1)=q-1$ common roots counted with multiplicity with $\prod_{\substack{s\in \mathbb{F}_q^*}}\left(g_0(z)+sY \right)^{q^h}$. It follows that $G_{0,u_2}(Y)$ has exactly $q^h(q-2)+1-(q-1)=q^h(q-2)-q+2$ zeros of norm $q^{d_2-\delta}$. Now for the existence of these zeros in the fundamental domain, if we consider
\[ Q(X)=\frac{\mathcal{N}_{0,u_2}\left(e_A\left(\frac{u_2}{N}\right)X\right)}{\beta_0e_A\left(\frac{u_2}{N}\right)^{q^h(q-2)+1}}=1-X^{{q^h(q-2)+1}}+\sum_{i=1}^{h-1}\frac{\beta_i}{\beta_0}e_A\left( \frac{u_2}{N}\right)^{q^i-1}(1-X^{q^h(q-2)+q^i}), \]
we have a one-to-one mapping between the roots of $Q$ and $\mathcal{N}_{0,u_2}$ which preserves the $K_\infty$-rationality. Furthermore, since $|e_A\left(\frac{u_2}{N}\right)|<1$, we get, modulo the maximal ideal $\mathfrak{m_{\mathbb{C_\infty}}}=\left\{\omega\in\mathcal{O}_{\mathbb{C}_\infty}\,\middle|\, |\omega|<1\right\}$ (i.e., in $\mathcal{O}_{\mathbb{C}_\infty}/\mathfrak{m_{\mathbb{C}_\infty}}\cong \bar{\mathbb{F}}_q$), that  $\bar Q(X)=1-X^{{q^h(q-2)+1}}$. So, $\bar Q(X)$ has $q-1$ roots in $\mathbb{F}_q$ since $q-1$ divides ${q^h(q-2)+1}$, and ${q^h(q-2)+1-(q-1)}$ roots in $\bar {\mathbb{F}}_q\setminus\mathbb{F}_q$. These roots are distinct as the only root of the formal derivative of $\bar Q$ is $0$. Thus by Proposition \ref{pro:hensel} (Hensel's Lemma), they lift to distinct roots with distinct respective residues. There are exactly $q-1$ roots in $\mathbb{F}_q$ which lift to $K_\infty$-rational roots of $\mathcal{N}_{0,u_2}$. The ones that cancel out with the denominator as the roots of the denominator are $K_\infty$-rational. Hence, the $q^h(q-2)-q+2$ roots of $G_{0,u_2}(Y)$ cannot be $K_\infty$-rational otherwise there would be double roots in the residue field. The non $K_\infty$-rational roots of $Q$ are of the form $\mu +\mu_0$ where $|\mu_0|<|\mu|=1$ and $\mu\notin K_\infty$, note that $|\mu|=|\mu|_i$, as in the residue field $\bar{\mathbb{F}}_q$, we have $\overline{\mu}=\overline{\mu+\mu_0}\notin \mathbb{F}_q$. Hence, the non $K_\infty$-rational roots of $\mathcal{N}_{0,u_2}(Y)$ (roots of $G_{0,u_2}(Y)$) are of the form $e_A\left(\frac{u_2}{N}\right)(\mu +\mu_0)=\frac{u_2}{N}\mu+o(\frac{u_2}{N}\mu)$ and their norms are $q^{d_2-\delta}$. So, if $y=\frac{u_2}{N}\mu+o(\frac{u_2}{N}\mu)$ is such a root and $y=e_A\left(\frac{u_1}{N}z\right)$, as $\left|\frac{u_1}{N}z\right|=\left|\frac{u_2}{N}\right|$, we get $y=\frac{u_1}{N}z+o\left(\frac{u_2}{N}\right)$ then $\frac{u_2\mu-u_1z}{N}=o\left(\frac{u_2}{N}\right)$. Hence, we must have $|z|=|z|_i$, otherwise, since $|z|=\left|\frac{u_2}{u_1}\right|$, by Proposition \ref{pro:imaginary} we would get $|\frac{u_2\mu-u_1z}{N}|=|\frac{u_2}{N}\mu|>o\left(\frac{u_2}{N}\right)$. Therefore, for any of these roots $y$ such that $e_A\left(\frac{u_1}{N}z\right)=y$, we have $z\in \mathcal{F}_{d_2-d_1}$. Also $z$ exists by surjectivity of $e_A$ (Proposition \ref{pro:surjective}), thus the number of zeros of $G_{0,u_2}\left(e_A\left(\frac{u_1}{N}z\right) \right)$ on $\mathcal{F}_{d_2-d_1}$ is a multiple of $q^h(q-2)-q+2$.

For the slope $0$, since $|e_A\left(\frac{u_2}{N} \right)|<1$, $\mathcal{N}_{0,u_2}(Y)$ has no common zeros of norm $1$ shared with the denominator. So, the number of zeros of $G_{0,u_2}(Y)$ in that case is the number of zeros of $\mathcal{N}_{0,u_2}(Y)$ of norm $1$ which is $q^{h-1}-1$ so if $y$ is such a root by Proposition \ref{pro:preimage} there is a $\omega\in \mathcal{F}$, in particular $|\omega|=|\omega|_i=1$ such that $y=e_A\left(\omega\right)=e_A\left(\frac{u_1}{N}\left(\frac{N}{u_1}\omega\right)\right)$. If we set $z=\frac{N}{u_1}\omega$ we have by Proposition \ref{pro:imaginary0}
$|z|_i=|\frac{N}{u_1}||\omega_i|=|\frac{N}{u_1}|=|\frac{N}{u_1}||\omega|=|z|$. Thus $z\in \mathcal{F}_{\delta-d_1}$. So, the zeros of $G_{0,u_2}\left(e_A\left(\frac{u_1}{N}z\right) \right)$ lie in $\mathcal{F}_{\delta-d_1}$ and their total number is a multiple of $q^{h-1}-1$.

Now, for the exact number of zeros for each case we have to compute the multiple which are the number of pre-image for each zero of $G_{0,u_2}(Y)$.

 If $y=e_A\left(\frac{u_1}{N}z \right)=e_A\left(\frac{u_1}{N}z' \right)$ a zero of $\mathcal{N}_{0,u_2}(Y)$, we have  $e_A\left(\frac{u_1}{N}(z-z')\right)=0$ therefore $\frac{u_1}{N}(z-z')\in A$ hence $z'=\frac{N}{u_1}a+z$ where $a\in A$.
 
 For the case $z\in\mathcal{F}_{d_2-d_1}$, since $|z|_i=|z|=|z'|=|z'|_i=q^{d_2-d_1}$ we have $|\frac{N}{u_1}a|\leq q^{d_2-d_1}$.
 So $|a|<q^{-\delta+d_2}$, it follows that $a=0$. Thus the number of pre-image of $y$ in $\mathcal{F}_{d_2-d_1}$ is $1$.  
 
 For the case $z\in \mathcal{F}_{\delta-d_1}$,  as in the previous case, we have $|\frac{N}{u_1}a|\leq q^{\delta-d_1}$, so $|a|\leq1$ and we have that the $a$ are in $\mathbb{F}_q$ whose cardinality is $q$. Thus the number of pre-image of $y$ in $\mathcal{F}_{\delta-d_1}$ is $q$. 
 Hence the number of zeros of $S_{\left(\frac{u_1}{N},\frac{u_2}{N}\right)}^{(k)}$ in $\mathcal{F}_{d_2-d_1}$ and $\mathcal{F}_{\delta-d_1}$ is $q^h(q-2)-q+2$  and $q(q^{h-1}-1)$ respectively.
\end{proof}
\begin{rem}
    As we saw, summing partial Eisenstein series can give us modular forms for a different subgroup and new location of zeros, but we will see below that not all sums give us new zero locations. 
\end{rem}
Set $\mathfrak{n}=(N)$, consider the quotient group ${\Gamma(\mathfrak{n}) \setminus \Gamma_0(\mathfrak{n})}\cong \left\{\begin{pmatrix}
    a & b \\ 0 & d
\end{pmatrix}\in GL(2,A/N),ad\in \mathbb{F}_q^* \right\}  $ and now consider
\[ H^{(k)}_{\left(\frac{u_1}{N},\frac{u_2}{N}\right)}(z)=\sum_{\gamma \in \Gamma(\mathfrak{n}) \setminus \Gamma_0(\mathfrak{n})} \left(E^{(k)}_{\left(\frac{u_1}{N},\frac{u_2}{N}\right)}\middle|\gamma\right)(z)=\sum_{\gamma \in \Gamma(\mathfrak{n}) \setminus \Gamma_0(\mathfrak{n})}\sum_{\substack{(\alpha_1,\alpha_2)\in (N^{-1}A)^2 \\ (\alpha_1,\alpha_2)\equiv u \mod A}}j(\gamma,z)^{-k}\frac{1}{(\alpha_1 (\gamma \cdot z)+\alpha_2)^k}. \]
\begin{pro}
     With the above notation $H^{(k)}_{\left(\frac{u_1}{N},\frac{u_2}{N}\right)}$ is a modular form for $\Gamma_0{\mathfrak{(n)}}$ and if $\gcd(u_1,N)=1$, $H^{(k)}_{\left(\frac{u_1}{N},\frac{u_2}{N}\right)}(z)=-N^k\sum_{\bar a\in (A/N)^*}\sum_{a\in \bar a}G_{k,A}(t_A(az))$. 
\end{pro}
\begin{proof}

From \cite[3.1 definition]{Gekeler1986}, the slash operator is associative as it defines a right operation which makes the series defined above invariant under $\Gamma_0(\mathfrak{n})$ as it is already invariant for $\Gamma(\mathfrak{n})$. Furthermore, for $\gamma=\begin{pmatrix}
    a & b \\ c & d
\end{pmatrix}$ and $(\alpha_1,\alpha_2)=(\frac{u_1}{N}+P_1,\frac{u_2}{N}+P_2)$, we have
\begin{align*}
    j(\gamma,z)^{-k}\frac{1}{(\alpha_1 (\gamma \cdot z)+\alpha_2)^k} &= \frac{1}{((a\alpha_1 +c\alpha_2)z+(b\alpha_1+d\alpha_2))^k} \\
    &=\frac{N^k}{(au_1 +cu_2+ (aP_1 +cP_2)N)z+(bu_1+du_2+(bP_1 +dP_2)N)^k}.
\end{align*}
Since $\gamma$ is invertible $\begin{cases}
    aP_1 +cP_2 &= x \\
    bP_1 +dP_2 &= y
\end{cases}$ always has a solution hence $(aP_1 +cP_2,bP_1 +dP_2)$ runs through all of $A^2$. Thus
\[ \sum_{\substack{(\alpha_1,\alpha_2)\in (N^{-1}A)^2 \\ (\alpha_1,\alpha_2)\equiv u \mod A}}j(\gamma,z)^{-k}\frac{1}{(\alpha_1 (\gamma \cdot z)+\alpha_2)^k} = \sum_{(x,y)\in A^2}\frac{N^k}{((au_1 +cu_2+ xN)z+(bu_1+du_2+yN))^k}. \]
Furthermore, since $c=0 \mod \mathfrak{n}$ we have 
\begin{equation}\label{eq:lasts}\sum_{\substack{(\alpha_1,\alpha_2)\in (N^{-1}A)^2 \\ (\alpha_1,\alpha_2)\equiv u \mod A}}j(\gamma,z)^{-k}\frac{1}{(\alpha_1 (\gamma \cdot z)+\alpha_2)^k}=\sum_{(x,y)\in A^2}\frac{N^k}{((au_1 + xN)z+(bu_1+du_2+yN))^k}.
\end{equation}
We know that $ d=\epsilon a^{-1} \mod (N)$ where $\epsilon \in \mathbb{F}_q^*$. Furthermore, since $u_1$ is invertible modulo $\mathfrak{n}$, $y$ runs through all $A$ and $b$ runs through a set of representatives of class modulo $\mathfrak{n}$, we have $bu_1+du_2+yN$ runs through all of $A$.

Hence \[\sum_{\gamma \in \Gamma(\mathfrak{n}) \setminus \Gamma_0(\mathfrak{n})}\sum_{\substack{(\alpha_1,\alpha_2)\in (N^{-1}A)^2 \\ (\alpha_1,\alpha_2)\equiv u \mod A}}j(\gamma,z)^{-k}\frac{1}{(\alpha_1 (\gamma \cdot z)+\alpha_2)^k}=(q-1)\sum_{\bar a\in (A/N)^*}\sum_{a\in \bar a}\sum_{y\in A}\frac{N^k}{(az+y)^k}.\]
Thus, as we saw before, $H^{(k)}_{\left(\frac{u_1}{N},\frac{u_2}{N}\right)}(z)=-N^k\sum_{\bar a\in (A/N)^*}\sum_{a\in \bar a}G_{k,A}(t_A(az))$
\end{proof}
\begin{rem}
    As shown in \cite{GEKELER2012127} $G_{k,A}(t_A(az))$ has strictly decreasing spectral norm in $a$, hence the dominant term is $\sum_{a\in \mathbb{F}_q^*} G_{k,A}(t_A(az))= -G_{k,A}(t_A(z))$ hence for $H^{(k)}_{\left(\frac{u_1}{N},\frac{u_2}{N}\right)}(z)$ the zero locations and multiplicity is handled by Theorem \ref{thm:gek_zero} by taking $z=\frac{z'}{N}$ taking $u'_1=1$. 
\end{rem}
\begin{pro}
    If $\gcd(u_1,N)>1$ then $H^{(k)}_{\left(\frac{u_1}{N},\frac{u_2}{N}\right)}(z)=0$.
\end{pro}
\begin{proof}
   From  equation \eqref{eq:lasts} \[\sum_{\substack{(\alpha_1,\alpha_2)\in (N^{-1}A)^2 \\ (\alpha_1,\alpha_2)\equiv u \mod A}}j(\gamma,z)^{-k}\frac{1}{(\alpha_1 (\gamma \cdot z)+\alpha_2)^k}=\sum_{(x,y)\in A^2}\frac{N^k}{((au_1 + xN)z+(bu_1+du_2+yN))^k}.\]
    If we set $\gcd(u_1,N)=g_1$ and $u_1=u_1'g_1$ and $N=N'g_1$ we have
    $$\sum_{\substack{(\alpha_1,\alpha_2)\in (N^{-1}A)^2 \\ (\alpha_1,\alpha_2)\equiv u \mod A}}j(\gamma,z)^{-k}\frac{1}{(\alpha_1 (\gamma \cdot z)+\alpha_2)^k}=\sum_{(x,y)\in A^2}\frac{N^k}{\left(\left(au_1 + xN\right)z+g_1\left(bu'_1+d\frac{u_2}{g_1}+yN'\right)\right)^k}.$$
    Since $u'_1$ invertible modulo $(N')$, $y$ runs through all $A$ and $b$ runs through a set of representatives of classes modulo $(N)$. Thus, $b$ runs through each representative of a class modulo $(N')$ exactly $[(N'):(N)]$ times (the size of the kernel of $A/N\to A/N'$). which is divisible by $q$. We have $bu_1'+d\frac{u_2}{g_1}+yN'$ runs through all of $d\frac{u_2}{g_1}+A$. so we get
    \small{\[
    \sum_{b\in A/N}\sum_{(x,y)\in A^2}\frac{N^k}{\left(\left(au_1 + xN\right)z+g_1\left(bu'_1+d\frac{u_2}{g_1}+yN'\right)\right)^k}=[(N'):(N)]\sum_{(x,y)\in A^2}\frac{N^k}{\left(\left(au_1 + xN\right)z+g_1\left(d\frac{u_2}{g_1}+y\right)\right)^k}
    \]}
    Since $q$ divides $[(N'):(N)]$, we get $H^{(k)}_{\left(\frac{u_1}{N},\frac{u_2}{N}\right)}(z)=0$.
\end{proof}

\chapter*{Acknowledgements}

I want to acknowledge AIMS and its funders for supporting this work, as well as my supervisor, Dr Liam Baker for introducing me to this project and his support, My assigned TA and Teacher Brice Razakinroro for his advice during my studies at AIMS.

\underline{AI disclosure}: The author used AI-assisted tools solely to improve the English language and clarity of the introduction. The author reviewed and revised the suggested text and takes full responsibility for the mathematical content, arguments, and conclusions presented in this paper.

\bibliographystyle{myabbrvnat}
\bibliography{references}

\end{document}